\documentclass[preprint,11pt,authoryear]{elsarticle}
\usepackage[a4paper,margin=2.5cm]{geometry}
\usepackage{setspace}
\usepackage{amsmath,amssymb,amsthm,mathtools}
\usepackage{booktabs,multirow,array,tabularx}
\usepackage{microtype}
\usepackage{enumitem}\setlist{itemsep=1pt,parsep=0pt,topsep=4pt}
\usepackage{algorithm}
\usepackage[noend]{algpseudocode}
\usepackage{pgfplots}\pgfplotsset{compat=1.16}
\usepackage{xcolor}
\usepackage{url}
\usepackage[hidelinks]{hyperref}
\protected\def\BBA{\&}

\let\NATcitet\citet
\let\NATciteauthor\citeauthor
\makeatletter
\renewcommand{\citet}{\begingroup\def\BBA{and}\@ifnextchar[{\apa@ta}{\apa@tb}}
\def\apa@ta[#1]{\@ifnextchar[{\apa@tc[#1]}{\apa@td[#1]}}
\def\apa@tc[#1][#2]#3{\NATcitet[#1][#2]{#3}\endgroup}
\def\apa@td[#1]#2{\NATcitet[#1]{#2}\endgroup}
\def\apa@tb#1{\NATcitet{#1}\endgroup}
\renewcommand{\citeauthor}[1]{\begingroup\def\BBA{and}\NATciteauthor{#1}\endgroup}
\makeatother
\newtheorem{theorem}{Theorem}
\newtheorem{lemma}{Lemma}
\newtheorem{proposition}{Proposition}
\newtheorem{corollary}{Corollary}
\theoremstyle{definition}
\newtheorem{definition}{Definition}

\newcommand{\FEAS}{\mathrm{FEAS}}
\newcommand{\OPT}{\mathrm{OPT}}
\newcommand{\SEQ}{\mathrm{SEQ}}
\newcommand{\Z}{\mathbb{Z}}
\newcommand{\R}{\mathbb{R}}
\newcommand{\Kp}{K^{+}}

\biboptions{sort}

\begin{document}
\begin{frontmatter}
\title{When Waves Compete: Complexity and the Price of Decoupling in Multi-Wave Bottleneck Transportation}

\author[a,b]{Raghav Paladugu}
\author[a]{Archana Khurana\corref{cor1}}
\ead{akhurana@umd.edu}

\cortext[cor1]{Corresponding author.}

\affiliation[a]{organization={Department of Mathematics, University of Maryland},
            city={College Park},
            state={MD},
            country={USA}}
\affiliation[b]{organization={Department of Computer Science, University of Maryland},
            city={College Park},
            state={MD},
            country={USA}}

\begin{abstract}
We study a multi-wave extension of the capacitated two-stage time-minimisation transportation problem. Waves of prescribed volume share origin supplies and link capacities, and the first wave must meet destination minima. We minimise the sum of the wave completion times, each the longest link time used. With the number of waves part of the input, the problem is strongly polynomial when the later waves are destination-free and share link times: an exact algorithm needs a number of maximum-flow computations independent of the number of waves. With common link times, destination minima or exact demands on every wave make it strongly NP-hard, with no constant-factor approximation unless P equals NP; own link times on destination-free later waves also make it strongly NP-hard. For every fixed number of waves, these variants are polynomial. With common link times and minima on totals over all waves instead, it is polynomial for two waves but strongly NP-hard for unboundedly many. With destination-free later waves sharing link times and a first wave nowhere faster, planning wave by wave is feasible whenever the instance is, and costs at most the number of non-empty waves times the optimum, a tight bound on this price of decoupling; one faster or exclusive first-wave link can make it arbitrarily worse or infeasible, respectively. Our implementation solved synthetic five-wave instances with one million links in under 40 seconds. On synthetic common-time instances with up to ten thousand links, sequential planning averaged 24 and 10 percent above the optimum under two tie-breaking rules.
\end{abstract}

\end{frontmatter}

\section{Introduction}\label{sec:intro}
Time-minimisation (bottleneck) transportation problems ask for a shipping plan whose \emph{longest} used transportation time is as small as possible \citep{Szwarc1965,Hammer1969,GarfinkelRao1971}; they model urgent deliveries. Many such operations dispatch goods in waves. In relief logistics, a first wave may be required to bring every affected area up to a minimum level as quickly as possible; further waves of committed volume, such as contracted lift, then leave from the same depots over the same lanes. In production--distribution, a first batch satisfies committed orders and later batches ship the remaining output. Because the waves draw on common stocks and link capacities, a fast first wave can consume exactly the fast lanes that later waves would need.

\citet{SharmaDahiyaVerma2010} introduced the capacitated two-stage (two-wave) problem, in which a first stage meets destination demands and a second ships the surplus over links whose capacities both stages share. \citet{KaurVermaDahiya2017} and \citet{KaurJainSharmaDahiya2024} prescribe the stage volumes (restricted flow), with first-stage destination minima and a \emph{destination-free} second stage, that is, one without destination requirements. Two papers point to three or more stages as open: \citet[p.~674]{XieLi2022} state that the capacitated multistage problem with at least three stages had not been studied (their class includes hierarchical models, and a capacitated three-level hierarchical model was later treated by \citealp{ZhangXie2024}), and \citet[p.~1787]{ZhouXie2026} list the extension of their reusable-route model beyond two stages as future work.

This paper studies the problem with an arbitrary number $K$ of waves, $K$ being part of the input. Three features of the model drive the results: every wave may reuse every route; supplies and link capacities are shared by all waves rather than allocated to them; and each wave has a prescribed total, while destination requirements are imposed on the first wave, on every wave, or on the total over the waves. Our contributions are as follows.
\begin{enumerate}
\item \textbf{A strongly polynomial algorithm for $K$ waves} (Theorem~\ref{thm:F}). When the later waves are destination-free and share their link times (the first wave may have its own), the problem is solved exactly with $O(|V_1|\,|V|)$ maximum-flow computations on a network with $O(mn)$ nodes and arcs, where $V_1$ and $V$ are the sets of distinct first-wave and later-wave times, with $0$ added; neither the number of computations nor the network depends on $K$. Two ingredients make this possible: the later waves interact only through the largest volume that the links of time at most $v$ can carry beside wave~1, for each time $v$, so that only the sorted prefix sums of their volumes matter (Lemma~\ref{lem:F1}), and one nested sequence of maximum-flow computations yields these largest volumes for all $v$ (Lemma~\ref{lem:F2}). The threshold-plus-flow-oracle technique is prior art (Section~\ref{sec:lit}), but none of the algorithms reviewed there is polynomial in the number of stages, and the known bounds for threshold enumeration are exponential in it (Proposition~\ref{prop:fixedK} and Section~\ref{sec:comp_setup}). For $K=2$ the algorithm is an alternative to the published two-stage methods.
\item \textbf{A hardness boundary} (Theorem~\ref{thm:DH}, Propositions~\ref{prop:Shard} and~\ref{prop:comb}, Corollary~\ref{cor:fixc}). With $K$ part of the input, the problem becomes strongly NP-hard, even with two distinct link times, if every wave has destination minima or exact demands (already under common times), or if the destination-free later waves have their own times. In the first case it admits no constant-factor approximation and, even with the times $1$ and $2$ only, no polynomial-time approximation scheme, unless P$=$NP (for demands of $0$ or $1$, hardness and inapproximability also follow from work on sums of bottlenecks in matchings; Section~\ref{sec:lit}).
These variants are polynomial for every fixed $K$ (Proposition~\ref{prop:fixedK}) and, with $K$ part of the input, when only a fixed number of later waves is of this kind (Corollary~\ref{cor:fixc}, Table~\ref{tab:map}). Under common times, minima on the total over the waves behave differently (Proposition~\ref{prop:comb}): two waves, or at most two finite times, keep the problem strongly polynomial; for every fixed $K\ge3$ it is at least as hard as Exact Perfect Matching in bipartite graphs (this is not an NP-hardness result); and with $K$ part of the input it is strongly NP-hard, even if all supplies, capacities and minima are $1$ and every wave ships two units.
\item \textbf{The price of decoupling} (Theorems~\ref{thm:pd1} and~\ref{thm:pd3}).
With destination-free later waves that share their link times and a first wave that is nowhere faster than them (in particular under common times),
planning the waves one at a time, the first wave first, each minimising its own completion time, is feasible whenever the instance is and costs at most $\Kp\le K$ times the optimum, where $\Kp$ is the number of non-empty waves; the factor is tight even under the most favourable tie-breaking, and sequential planning is optimal if some joint optimum has wave times that are non-decreasing in the processing order.
A single link that is faster for the first wave can make sequential planning arbitrarily worse, and one available to it only can make it infeasible, whereas the joint problem remains strongly polynomial.
\item \textbf{A computational study} (Section~\ref{sec:comp}). An implementation of Algorithm~\ref{alg:F} whose accelerations are proved exact solves synthetic instances with $10^6$ links, $K=5$ and at most $1{,}000$ distinct times in under 40\,s. On identical instances it is compared with IBM ILOG CPLEX on an equivalent, unstrengthened mixed-integer linear programming formulation, with threshold enumeration and with our implementations of two specialised two-stage methods, and the loss of two sequential rules is measured.
\end{enumerate}

\section{Related work}\label{sec:lit}
\paragraph{Bottleneck objectives} \citet{SrinivasanThompson1976} gave algorithms for total cost, bottleneck time and bottleneck shipment, and \citet{HinkleJarvis1982} extended time minimisation to flows in directed networks. \citet{PunnenZhang2007} observe that bottleneck network flows reduce to a logarithmic number of maximum-flow problems; Lemma~\ref{lem:F0} is the multi-wave form of this classical idea. Sums of bottlenecks appear within a single plan in the multiple bottleneck transportation problem \citep{WildKarwanKarwan1993} and over fixed groups of rows in the multiple bottleneck assignment problem of \citet{AnejaPunnen1999}, who state, citing \citet{RicheyPunnen1992}, that it is strongly NP-hard. The multi-level bottleneck assignment problem \citep{CarraresiGallo1984,DokkaKouvelaSpieksma2012,DokkaGoerigk2023} instead minimises the largest row sum, and its inapproximability \citep[Theorem~2.1]{DokkaGoerigk2023} concerns that objective. The problem of \citeauthor{AnejaPunnen1999}, with rows as destinations, columns as origins and groups as waves, is the special case of our problem with common times, as many origins as destinations, unit supplies and capacities, and an exact demand of $1$ at every destination in one given wave and of $0$ in the others. A sum of $K$ bottlenecks over a family of feasible sets can be minimised in polynomial time for fixed $K$ if a related auxiliary problem is polynomial \citep{KasperskiZielinski2013,PunnenNairAneja1995}; for unbounded $K$ the problem is strongly NP-hard, without a polynomial-time approximation scheme unless P$=$NP, already for perfect matchings of bipartite graphs, every edge having $K$ costs \citep{KasperskiZielinski2013}. For these matchings, a recent preprint \citep{FriemelHoitzKeldenichSchmidt2026} proves W[SAT]-hardness in $K$ and, unless P$=$NP, excludes the approximation factor $K^{1/(\log\log K)^{O(1)}}$ (its Theorem~9 and Corollary~10). In its constructions every edge has at most one positive cost, that is, belongs to at most one of $K$ classes; for such edge classes, strong NP-hardness is due to \citet{RicheyPunnen1992}, and \citet[Corollary~3.2, Theorem~3.3]{Monnot2008} excludes, unless P$=$NP, a polynomial-time approximation scheme and every constant factor, already for the costs $0$ and $1$ (fewest colours). With equally many nodes on both sides, replacing every edge $xy$ of a graph with such classes by a link $xd$, whose time is the positive cost of $xy$ (or $0$), and links $od$ and $oy$ of time $0$, with a new origin $o$ and a new destination $d$ demanded in the wave of the class of $xy$ (in any one wave if $xy$ has no class, like every $y$), gives an instance with common times, the same optimal value, unit supplies and capacities, and exact demands of $0$ or $1$. For such demands, also as minima with the totals that they imply, Theorem~\ref{thm:DH} is therefore not the first hardness or inapproximability result. It treats positive demands, positive times and minima by one short reduction with small data; with destination-free later waves that share their times, the sum objective alone does not cause hardness (Theorem~\ref{thm:F}).

\paragraph{Two-stage and multi-level models} For the problem of \citet{SharmaDahiyaVerma2010}, \citet{XieLi2022} gave a feasible-flow based algorithm; for an uncapacitated two-stage problem, \citet{SoniaMalhotra2002} proposed a polynomial-time algorithm that \citet{SharmaDahiyaVerma2010} report does not always reach an optimum (as summarised by \citealp[pp.~639, 674]{XieLi2022}). \citet{ZhouXie2026} treat exact per-stage destination demands. Other models partition the links between two levels \citep{SoniaPuri2004,SharmaVermaKaurDahiya2015,XieButtLi2017,KaurSharmaVermaDahiya2022,DingXie2023}, also with a prescribed first-phase volume \citep{KaurDahiyaSharma2025}, or between three \citep{JainDahiyaVerma2021,ZhangXie2024}, or partition the origins \citep{SoniaKhandelwalPuri2008,ZhangXie2025} or the destinations \citep{KaushalArora2018}; \citet{JainDahiyaSharmaVerma2019} treat an assignment problem with priority levels.

\paragraph{Position of this paper} Apart from one preprint, none of these transportation papers treats the number of stages or levels as part of the input: their algorithms search over threshold pairs or triples (those for partitioned origins also over origin partitions). The preprint, \citet{KamalahasanPaladuguKhurana2026}, requires every phase of the partitioned three-phase model of \citet{JainDahiyaVerma2021} to carry flow and shows that, with the number of phases part of the input, even deciding feasibility is strongly NP-complete, while every fixed number of phases is strongly polynomial. Its phases use disjoint link sets without capacities and split the total requirement freely, whereas our waves may reuse every route, share link capacities and have prescribed volumes. Our tools have precedents. Feasibility at fixed thresholds was reduced to one maximum flow by \citet{XieButtLi2017} and \citet{XieLi2022}, and the network of our Lemma~\ref{lem:FO}, without the nodes $g_k$, is used for two stages by \citet[Definition~1]{XieLi2022} and \citet[Proposition~2]{ZhouXie2026}. Lemma~\ref{lem:F2} is related to the theory of flows with multiple sinks of \citet{Megiddo1974}, by which the attainable inflow vectors of a set of sinks form a polymatroid (Lemmas~3.2 and~4.1 there); the network of our proof, with the level nodes and $t$ as its sinks, is of this kind. We give a short self-contained proof, which also covers the computation, and do not claim the lemma as new. For a fixed wave-1 threshold $\theta_1$, the maximum flows in its proof form a monotone parametric problem, which the algorithm of \citet{GalloGrigoriadisTarjan1989} solves, up to a constant factor, in the worst-case time of one preflow-push maximum flow; we do not use it. We are not aware of a comparison of joint and sequential (myopic) planning for this class of problems, but we do not survey the wider literature on myopic and rolling-horizon planning \citep[e.g.][]{BertazziMaggioni2018,SchieweSchoebel2022}. Our search used OpenAlex and Crossref (October 2026) with forward citations of ten core papers; Scopus and Web of Science were not searched; the literature on matchings, sums of bottlenecks, sequential planning and parametric flows was searched separately (November and December 2026). Where we did not read the full text, for example of \citet{PunnenNairAneja1995}, \citet{RicheyPunnen1992}, \citet{SoniaMalhotra2002}, \citet{SoniaPuri2004}, \citet{SoniaKhandelwalPuri2008} and \citet{WildKarwanKarwan1993}, we report only what the abstract or citing papers state.

\section{Model, conventions and variants}\label{sec:model}
Let $I=\{1,\dots,m\}$ be the origins, with supplies $a_i\in\Z_{\ge0}$, and $J=\{1,\dots,n\}$ the destinations. Link $(i,j)$ has capacity $u_{ij}\in\Z_{\ge0}$ and time $\tau^k_{ij}\in\R_{\ge0}\cup\{\infty\}$ when used in wave $k\in\{1,\dots,K\}$, where $\infty$ means the link is unavailable in that wave. Wave $k$ ships exactly $F_k\in\Z_{\ge0}$ units, and wave~1 must deliver at least $b_j\in\Z_{\ge 0}$ units to each destination $j$.

\begin{definition}[Multi-wave bottleneck transportation, MWBT]\label{def:mwbt}
A plan is $x=(x^k_{ij})\in\Z_{\ge0}^{K\times m\times n}$ satisfying
\begin{align}
&\textstyle\sum_{k}\sum_{j} x^k_{ij}\le a_i\ (i\in I), && \textstyle\sum_k x^k_{ij}\le u_{ij}\ ((i,j)\in I\times J), \label{eq:shared}\\
&\textstyle\sum_{i,j} x^k_{ij}=F_k\ (k=1,\dots,K), && \textstyle\sum_i x^1_{ij}\ge b_j\ (j\in J), \label{eq:totals}\\
&x^k_{ij}>0\Rightarrow \tau^k_{ij}<\infty. && \label{eq:avail}
\end{align}
The completion time of wave $k$ is $T_k(x)=\max\{\tau^k_{ij}:x^k_{ij}>0\}$, with $T_k(x)=0$ if wave $k$ is empty. The objective is to minimise $\sum_{k=1}^K T_k(x)$; its optimal value is denoted $\OPT$, with $\OPT=+\infty$ if no plan exists.
\end{definition}

As in the two-stage literature \citep{KaurVermaDahiya2017,KaurJainSharmaDahiya2024,XieLi2022}, where an empty stage has time zero or cannot occur, the sum objective corresponds to waves executed one after another: $T_k$ is the duration of wave $k$ from its dispatch, and $\sum_kT_k$ is the time at which the last wave is complete. Supplies and capacities are shared by the waves, not allocated to them, and $u_{ij}$ applies to the whole horizon, for example as a number of slots on a lane. The volumes $F_k$ are commitments, such as contracted lift or production batches, and they are exact: without later-wave destination requirements, an upper bound alone would let the later waves ship nothing. A destination-free wave models committed volume whose destination is immaterial, such as the second-stage surplus of \citet{SharmaDahiyaVerma2010} and \citet{XieLi2022}.
Upper limits on the total that a destination receives over all waves, and
objectives based on individual arrival times or deprivation costs, are outside the model.

\begin{definition}[Variants]\label{def:variants}
\emph{Availability:} \textbf{(C) common times}, $\tau^1=\dots=\tau^K$; \textbf{(C$_1$) first-wave-specific times}, $\tau^1$ arbitrary and $\tau^2=\dots=\tau^K=\tau$; \textbf{(S) wave-specific times}, arbitrary $\tau^k$. \emph{Demand:} \textbf{(D$_1$) first-wave minima only}, as in Definition~\ref{def:mwbt}; \textbf{(D$_{\mathrm{all}}$) minima $\sum_i x^k_{ij}\ge b^k_j$ in every wave}, or exact demands $\sum_i x^k_{ij}=d^k_j$ (then $F_k=\sum_jd^k_j$ is implied and not part of the data), with $b^k_j,d^k_j\in\Z_{\ge0}$; \textbf{(D$_\Sigma$) minima on the total}, $\sum_k\sum_ix^k_{ij}\ge b_j$ $(j\in J)$, in place of the wave-1 minima.
Problem (C$_1$,D$_1$) is the subject of Section~\ref{sec:F}. For $K=2$ and $\tau^1=\tau^2$ it is the problem of \citet{KaurVermaDahiya2017} and \citet{KaurJainSharmaDahiya2024}. It contains the problem of \citet{XieLi2022}, with demands $d$, as the special case $b=d$, $F_1=\sum_j d_j$, $F_2=\sum_i a_i-\sum_j d_j$. Problem (C,D$_{\mathrm{all}}$) with exact demands and $K=2$ is the problem of \citet{ZhouXie2026}. Table~\ref{tab:map} summarises the results.
\end{definition}

\begin{table}[t]\centering\footnotesize
\caption{Complexity of MWBT variants (Definition~\ref{def:variants}). ``Input'': $K$ is part of the input.}\label{tab:map}
\begin{tabularx}{\linewidth}{@{}>{\raggedright\arraybackslash}p{2.55cm}>{\raggedright\arraybackslash}p{2.45cm}>{\raggedright\arraybackslash}p{1.35cm}>{\raggedright\arraybackslash}p{3.75cm}>{\raggedright\arraybackslash}X@{}}\toprule
Availability & Demand & $K$ & Status & Source \\\midrule
(C$_1$) & (D$_1$) & input & strongly polynomial & Theorem~\ref{thm:F}; earlier algorithms for (C), $K=2$: \citet{KaurJainSharmaDahiya2024}; with $b=d$: \citet{SharmaDahiyaVerma2010,XieLi2022} \\
(S) & (D$_1$) or (D$_{\mathrm{all}}$) & fixed & strongly polynomial & Proposition~\ref{prop:fixedK}; earlier algorithm for (C), $K=2$, exact demands: \citet{ZhouXie2026} \\
(C) & (D$_{\mathrm{all}}$), exact or minima & input & strongly NP-hard, also with two times; no constant-factor approximation unless P$=$NP & Theorem~\ref{thm:DH}; for demands of $0$ or $1$ also earlier work (Section~\ref{sec:lit}) \\
(S), later waves with own times & (D$_1$) & input & strongly NP-hard, also with two times & Proposition~\ref{prop:Shard} \\
(C$_1$), but own times on $c$ later waves & (D$_1$), but minima or exact demands on these waves & input, $c$ fixed & strongly polynomial; exponent grows with $c$ & Corollary~\ref{cor:fixc} \\
\addlinespace
(C) & (D$_\Sigma$) & at most 2 & strongly polynomial & Proposition~\ref{prop:comb}(a) \\
(C), at most two finite link times & (D$_\Sigma$) & input & strongly polynomial & Proposition~\ref{prop:comb}(a) \\
(C) & (D$_\Sigma$) & fixed, $\ge3$ & at least as hard as Exact Perfect Matching, also with three finite times & Proposition~\ref{prop:comb}(b) \\
(C) & (D$_\Sigma$) & input & strongly NP-hard, also with two units per wave & Proposition~\ref{prop:comb}(c) \\
\bottomrule
\end{tabularx}
\end{table}

\subsection{Threshold reformulation and the feasibility oracle}
Complexity statements assume integer or rational link times. Let $V_k=\{0\}\cup\{\tau^k_{ij}<\infty\}$. In each variant, for a threshold vector $\theta\in V_1\times\dots\times V_K$, let $\FEAS(\theta)$ denote the existence of a plan in which wave $k$ uses only links with $\tau^k_{ij}\le\theta_k$. $\FEAS$ is monotone: $\theta\le\theta'$ componentwise and $\FEAS(\theta)$ imply $\FEAS(\theta')$.

\begin{lemma}[Threshold reformulation]\label{lem:F0}
$\OPT=\min\{\sum_k\theta_k:\theta\in V_1\times\dots\times V_K,\ \FEAS(\theta)\}$, with $\min\emptyset=+\infty$.
\end{lemma}
\begin{proof}
Every plan $x$ is feasible at $T(x)\in V_1\times\dots\times V_K$, and a plan feasible at $\theta$ has $T(x)\le\theta$. In particular, a plan feasible at a minimising $\theta$ is optimal.
\end{proof}

\begin{lemma}[{Feasibility oracle; cf.\ \citealp{XieButtLi2017}; \citealp[Def.~1]{XieLi2022}; \citealp[Prop.~2]{ZhouXie2026}}]\label{lem:FO}
Let wave $k$ have a set $A_k$ of usable links, integral destination bounds $l^k_j\le\sum_i x^k_{ij}\le h^k_j\le\infty$ and an exact total $F_k$, and let supplies and capacities be shared as in~\eqref{eq:shared}. One maximum-flow computation on a network with $O(mn+Kn)$ nodes and $O(Kmn)$ arcs decides whether an integral plan exists, and finds one if so.
\end{lemma}
\begin{proof}
Take arcs, with lower and upper bounds in brackets, $s\to o_i$ $[0,a_i]$, $o_i\to\ell_{ij}$ $[0,u_{ij}]$, $\ell_{ij}\to d^k_j$ $[0,\infty)$ for $(i,j)\in A_k$, $d^k_j\to g_k$ $[l^k_j,h^k_j]$, and $g_k\to t$ $[F_k,F_k]$. Reading $x^k_{ij}$ as the flow on $\ell_{ij}\to d^k_j$, integral feasible flows and integral plans correspond one-to-one, because the flow on every other arc is the sum that its bounds restrict. The standard transformation of lower bounds \citep{AhujaMagnantiOrlin1993} leaves one maximum-flow problem with integral data, which has an integral solution.
\end{proof}

\begin{proposition}[{Fixed $K$; cf.\ \citealp{KasperskiZielinski2013,PunnenNairAneja1995}}]\label{prop:fixedK}
For every fixed $K$, MWBT under availability (S), and hence under (C$_1$) and (C), with demand regime (D$_1$) or (D$_{\mathrm{all}}$) (minima or exact demands), is solvable in strongly polynomial time, with at most $\prod_k|V_k|\le(mn+1)^K$ calls of the oracle of Lemma~\ref{lem:FO}.
\end{proposition}
\begin{proof}
By Lemma~\ref{lem:F0}, it suffices to call the oracle at every $\theta\in V_1\times\dots\times V_K$ and to keep a feasible $\theta$ of least $\sum_k\theta_k$ with the plan found there ($\OPT=+\infty$ if there is none). For fixed $K$ these are polynomially many maximum-flow computations, strongly polynomial with shortest augmenting paths \citep{AhujaMagnantiOrlin1993}, and comparisons and sums of at most $K$ link times.
\end{proof}

\section{A strongly polynomial algorithm for destination-free later waves}\label{sec:F}

Throughout this section we assume (C$_1$,D$_1$): wave~1 may have its own times $\tau^1$, and the later waves share one time matrix $\tau$ and have no destination requirements. Let $V=\{0\}\cup\{\tau_{ij}<\infty\}=\{v_0<v_1<\dots<v_p\}$ and $A(v)=\{(i,j):\tau_{ij}\le v\}$, so that $A(v)\subseteq A(v')$ for $v\le v'$ (for $K=1$ put $\tau\equiv\infty$, so that $V=\{0\}$ and $A(0)=\emptyset$).

\begin{definition}\label{def:phi}
An \emph{admissible pair} for $\theta_1\in V_1$ is a pair $(x^1,w)$ of non-negative integral $m\times n$ matrices such that $x^1$ is supported on $\{(i,j):\tau^1_{ij}\le\theta_1\}$, with $\sum_{i,j}x^1_{ij}=F_1$ and $\sum_i x^1_{ij}\ge b_j$ for every $j$; $w$ is supported on $A(v_p)$; $x^1+w\le u$; and the row sums of $x^1+w$ are at most $a$. For $v\in V$, let $\Phi_{\theta_1}(v)$ be the largest $w(A(v)):=\sum_{(i,j)\in A(v)}w_{ij}$ over all admissible pairs, and $-\infty$ if there is none, that is, if wave~1 alone is infeasible at $\theta_1$. Sort the later volumes as $F_{\sigma(1)}\le\dots\le F_{\sigma(K-1)}$, let $C_r=\sum_{r'\le r}F_{\sigma(r')}$, and let $s^*_r(\theta_1)=\min\{v\in V:\Phi_{\theta_1}(v)\ge C_r\}$, with $\min\emptyset=+\infty$.
\end{definition}

\begin{lemma}[Aggregation and splitting]\label{lem:F1}
Fix $\theta\in V_1\times V^{K-1}$. Let $\pi$ order waves $2,\dots,K$ so that $s_r:=\theta_{\pi(r)}$ is non-decreasing, and let $C^\pi_r=\sum_{r'\le r}F_{\pi(r')}$.
\begin{enumerate}
\item[(a)] If $\FEAS(\theta)$, then some admissible pair $(x^1,w)$ for $\theta_1$ has $w(A(s_r))\ge C^\pi_r$ for every $r$.
\item[(b)] Conversely, any such pair yields a plan feasible at $\theta$.
\end{enumerate}
\end{lemma}
\begin{proof}
(a) From a plan feasible at $\theta$ take $x^1$ and $w=\sum_{k\ge2}x^k$. The waves $\pi(1),\dots,\pi(r)$ use only links of $A(s_r)$, because the sets $A(\cdot)$ are nested, so $w(A(s_r))\ge C^\pi_r$.

(b) For $r=1,\dots,K-1$ in turn, let wave $\pi(r)$ take any $F_{\pi(r)}$ remaining integral units of $w$ on $A(s_r)$. Earlier waves took $C^\pi_{r-1}$ units, so at least $w(A(s_r))-C^\pi_{r-1}\ge F_{\pi(r)}$ remain there. Left-over units are dropped.
\end{proof}

\begin{lemma}[Simultaneous maximality]\label{lem:F2}
Let wave~1 be feasible at $\theta_1\in V_1$. Then a single admissible pair $(x^1,w)$ has $w(A(v))=\Phi_{\theta_1}(v)$ for \emph{every} $v\in V$. It is obtained by opening, in increasing order of $v\in V$, the level arcs of the network below and augmenting one flow without restarting.
\end{lemma}
\begin{proof}
Let $N$ have the arcs, with capacities in brackets, $s\to o_i$ $[a_i]$ and $o_i\to\ell_{ij}$ $[u_{ij}]$; $\ell_{ij}\to d_j$ $[\infty]$ if $\tau^1_{ij}\le\theta_1$, $d_j\to t$ $[b_j]$, $d_j\to e$ $[\infty]$ and $e\to t$ $[F_1-\sum_jb_j]$ (we assume $F_1\ge\sum_jb_j$, since otherwise no plan exists); and $\ell_{ij}\to\lambda_{\tau_{ij}}$ $[\infty]$ if $\tau_{ij}<\infty$, with level arcs $\lambda_v\to z$ $[\infty]$. For $r=-1,0,\dots,p$, let $N_r$ keep only the level arcs of $v_0,\dots,v_r$. The arcs into $t$ have total capacity $F_1$, so the integral flows from $s$ into $t$ and $z$ with $t$-inflow (flow entering $t$) $F_1$ saturate them and, through $x^1_{ij}=f(\ell_{ij}\to d_j)$ and $w_{ij}=f(\ell_{ij}\to\lambda_{\tau_{ij}})$, correspond one-to-one to admissible pairs: in $N$ to all of them, and in $N_r$ to those with $w$ supported on $A(v_r)$. The flow on the level arcs of $v_0,\dots,v_r$ is $w(A(v_r))$. In particular, wave~1 is feasible at $\theta_1$ if and only if the maximum $s$--$t$ flow of $N_{-1}$ is $F_1$.

Start from an integral flow of $N_{-1}$ with $t$-inflow $F_1$. In phase $r=0,\dots,p$, open the level arc of $v_r$ and augment along simple $s$--$z$ paths of the residual graph until none remains. No residual arc enters $t$, because the arcs into $t$ are saturated. So the $t$-inflow stays $F_1$, and the flow $f_r$ at the end of phase $r$, having no augmenting path to $t$ or $z$, is a maximum flow of $N_r$ into $t$ and $z$. An admissible pair, with $w$ restricted to $A(v_r)$, is a flow of $N_r$ of value $F_1+w(A(v_r))$; hence the $z$-inflow of $f_r$ is $\Phi_{\theta_1}(v_r)$. A simple path to $z$ uses no residual arc leaving $z$, so level arcs never lose flow, and the final flow attains $\Phi_{\theta_1}(v)$ for every $v\in V$.
\end{proof}

\begin{theorem}\label{thm:F}
Under (C$_1$,D$_1$),
\[
\OPT=\min_{\theta_1\in V_1}\Bigl[\theta_1+\sum_{r=1}^{K-1}s^*_r(\theta_1)\Bigr],
\]
where wave-1-infeasible values of $\theta_1$ contribute $+\infty$. Algorithm~\ref{alg:F} finds an optimal integral plan, listed by its at most $K+2mn$ positive entries, or that none exists, with $O(|V_1|\,|V|)$ maximum-flow computations on a network with $O(mn)$ nodes and arcs, plus $O(K\log K+|V_1|(K+|V|))$ further operations. It is strongly polynomial with $K$ part of the input, and the number of flow computations does not depend on $K$.
\end{theorem}
\begin{proof}
\emph{Achievability.} Let wave~1 be feasible at $\theta_1$ with all $s^*_r=s^*_r(\theta_1)$ finite. As $C_r$ is non-decreasing in $r$, so is $s^*_r$. The pair of Lemma~\ref{lem:F2} has $w(A(s^*_r))=\Phi_{\theta_1}(s^*_r)\ge C_r$ for every $r$, so by Lemma~\ref{lem:F1}(b), with $\theta_{\sigma(r)}=s^*_r$, it yields a plan of value at most $\theta_1+\sum_rs^*_r$.

\emph{Optimality.} Let $\theta$ be feasible, with later thresholds $s_1\le\dots\le s_{K-1}$ in the order $\pi$. By Lemma~\ref{lem:F1}(a), $\Phi_{\theta_1}(s_r)\ge C^\pi_r\ge C_r$, because any $r$ later volumes sum to at least the $r$ smallest. Hence $s_r\ge s^*_r(\theta_1)$ and $\sum_k\theta_k\ge\theta_1+\sum_rs^*_r(\theta_1)$. With Lemma~\ref{lem:F0}, this gives the formula.

\emph{Complexity.} For each $\theta_1\in V_1$, and once more at the recorded one, Algorithm~\ref{alg:F} computes one maximum flow for wave~1 and one per level (a maximum $s$--$z$ flow of the residual graph without the arcs leaving $z$, added to the current flow), on the network of Lemma~\ref{lem:F2}, which has $O(mn)$ nodes and arcs because $|V|\le mn+1$. Any strongly polynomial algorithm can be used \citep[e.g.][]{Dinic1970}. Sorting the volumes takes $O(K\log K)$ operations, merging the targets $C_r$ with the levels $O(K+|V|)$ per $\theta_1$, and the split $O(K+mn)$: it moves along the later-wave links sorted by time, of which each $A(s^*_r)$ is a prefix, and every step completes a wave or exhausts a link. The terms in $mn$, like the sorting of the link times, are within the bound of one maximum-flow computation; besides flow values and $F_1-\sum_jb_j$, only sums of at most $K$ input numbers are formed.
\end{proof}

\begin{algorithm}[t]
\caption{The algorithm of Theorem~\ref{thm:F} (basic form)}\label{alg:F}
\begin{algorithmic}[1]
\State \textbf{if} $F_1<\sum_jb_j$ \textbf{then return} \emph{infeasible}; sort $F_2,\dots,F_K$; compute prefix sums $C_1\le\dots\le C_{K-1}$; $\mathrm{best}\gets+\infty$
\For{$\theta_1\in V_1$ in increasing order}
  \State compute an integral maximum $s$--$t$ flow of $N_{-1}$ (wave~1, no level arcs); \textbf{if} it is less than $F_1$ \textbf{then continue}
  \For{$v\in V$ in increasing order}
     \State open the level arc $\lambda_v\to z$; augment along simple $s$--$z$ paths until none remains; $\Phi(v)\gets$ $z$-inflow
  \EndFor
  \State $s^*_r\gets\min\{v:\Phi(v)\ge C_r\}$ for all $r$; \textbf{if} $\theta_1+\sum_r s^*_r<\mathrm{best}$ \textbf{then} update $\mathrm{best}$, record $\theta_1$
\EndFor
\State \textbf{if} no $\theta_1$ was recorded \textbf{then return} \emph{infeasible}
\State at the recorded $\theta_1$, repeat lines 3--6; split the final $w$ as in Lemma~\ref{lem:F1}(b), wave $\sigma(r)$ taking $F_{\sigma(r)}$ units on $A(s^*_r)$ for $r=1,\dots,K-1$; \Return plan
\end{algorithmic}
\end{algorithm}

\subsection{An implementation with exact accelerations}\label{sec:impl}
Our implementation of Algorithm~\ref{alg:F}, called TF-fast below (C++, single thread, integer arithmetic), adds nine accelerations, A1--A9, proved exact in \ref{app:accel}; no heuristic pruning is used. Unless stated otherwise, TF-fast denotes the default variant, which computes only the crossings $s^*_r$, by binary search with rollback (A4), and searches $V_1$ by interval branch-and-bound (A9). The \emph{linear-crossing} variant (A4 off) instead finds the crossings by opening the levels one by one, and the \emph{ascending} variant (A9 off) scans $V_1$ in increasing order; all three use bounds from the monotonicity of $\Phi_{\theta_1}$ in $\theta_1$ (A6). The default needs $O(|V_1|\min(K,|V|)\log(|V|+1))$ maximum-flow computations, a bound that, unlike the $O(|V_1|\,|V|)$ of Algorithm~\ref{alg:F}, grows with $K$ and is not always the smaller one.

\section{Other destination requirements, and own times}\label{sec:DH}

Theorem~\ref{thm:F} allows destination requirements on the first wave only. We now ask what happens if every wave (Theorem~\ref{thm:DH}), a fixed number of waves (Corollary~\ref{cor:fixc}) or only all waves together (Proposition~\ref{prop:comb}) have such requirements, and if the later waves have their own times (Proposition~\ref{prop:Shard}). We first keep common times and impose destination requirements in every wave. For fixed $K$, Proposition~\ref{prop:fixedK} still applies, in agreement with the remark of \citet[pp.~1760, 1787]{ZhouXie2026} that their two-stage algorithms extend to more stages; with $K$ part of the input, Theorem~\ref{thm:DH} rules out a polynomial algorithm unless P$=$NP. An algorithm has \emph{approximation ratio} $\rho$ if, on every instance that has a plan, it returns one of value at most $\rho\,\OPT$; a \emph{polynomial-time approximation scheme} contains, for every $\varepsilon>0$, a polynomial-time algorithm of ratio $1+\varepsilon$.

\begin{theorem}\label{thm:DH}
Consider MWBT with common times, positive supplies and capacities, exact positive destination demands $\sum_i x^k_{ij}=d^k_j$ in every wave, and $K$ part of the input.
\begin{enumerate}
\item[(a)] Deciding whether $\OPT\le B$ is NP-complete in the strong sense, even if the only times are $1$ and $2$ and all data are at most $3K$.
\item[(b)] Unless P$=$NP, there is no polynomial-time approximation scheme, even under the restrictions of (a).
\item[(c)] Unless P$=$NP, there is no polynomial-time algorithm with a constant approximation ratio, even if the only times are $1$ and $K+1$ and all data are at most $K^2$.
\end{enumerate}
All this also holds for exact wave totals $F_k$ and destination minima $\sum_i x^k_{ij}\ge b^k_j$ in every wave, the model of Theorem~\ref{thm:F} with minima added to all later waves; the data bounds then apply to all data except the totals, which are at most $Kn$.
\end{theorem}
\begin{proof}
A plan has $Kmn$ integers, each at most $\max_ia_i$, so the decision problem is in NP.

Let $S_1,\dots,S_K$ ($K\ge2$) be sets with union $U\ne\emptyset$, and let $D_e=|\{v:e\in S_v\}|$. Build one wave per set and, for each $e\in U$, one destination $e$ and two origins $f_e$ and $\sigma_e$. The link $(f_e,e)$ has time~$1$ and every other link time $T\ge2$; $a(f_e)=u(f_e,e)=(K-1)D_e$, $a(\sigma_e)=u(\sigma_e,e)=(K-1)D_e+K$, and all other capacities are $1$; $d^v_e=K$ if $e\in S_v$, and $d^v_e=1$ otherwise. Every wave is non-empty, so a plan $x$ has value $K+(T-1)|C(x)|$, where $C(x)=\{v:T_v(x)=T\}$. The waves outside $C(x)$ ship to $e$ only on $(f_e,e)$; if no set $S_v$ with $v\in C(x)$ contained $e$, they would need at least $KD_e>u(f_e,e)$ units there. So $C(x)$ is a cover, that is, $\bigcup_{v\in C(x)}S_v=U$. Conversely, let $C$ be a cover. At each $e$, the waves outside $C$ need at most $K(D_e-1)+K-D_e=u(f_e,e)$ units and take them from $f_e$; the waves in $C$ take theirs from $\sigma_e$, whose supply and capacity equal the total demand at $e$. Hence $\OPT=K+(T-1)\,\mathrm{SC}$, where $\mathrm{SC}$ is the least size of a cover.

(a) Let $T=2$ and let $S_v$ be the set of the edges at vertex $v$ of a graph $G$ with at least two vertices and one edge. Covers are node covers, so $G$ has a node cover of size at most $k\le K$ if and only if $\OPT\le K+k$; deciding this is NP-complete \citep[NODE COVER]{Karp1972}. As $D_e\le2$, all data are at most $3K$, and $K$ is at most the number of input numbers, so all numbers, $B=K+k$ included, are polynomially bounded, which gives NP-completeness in the strong sense \citep{GareyJohnson1979}.

(b) In (a), let $G$ have no loops and degrees at most three. The complement of $C(x)$ is an independent set, and the largest size of one is $\alpha(G)=K-\mathrm{SC}\ge K/4$, because some vertex can be chosen and deleted with its at most three neighbours until none is left. So $\OPT=2K-\alpha(G)\le7\alpha(G)$, and a plan $x$ of value at most $(1+\varepsilon)\OPT$ gives an independent set of size $2K-(1+\varepsilon)\OPT\ge(1-7\varepsilon)\,\alpha(G)$ or more. A polynomial-time approximation scheme would thus give one for Maximum Independent Set on these graphs (those without edges being trivial), which is APX-complete \citep[Theorem~3.2]{AlimontiKann2000} and has none unless P$=$NP.

(c) Let $T=K+1$. Then $\OPT=K(1+\mathrm{SC})$, and a plan of value at most $\rho\,\OPT$ gives a cover of size at most $\rho(1+\mathrm{SC})-1\le(2\rho-1)\,\mathrm{SC}$; but approximating Set Cover within any constant factor is NP-hard \citep{DinurSteurer2014}. As $D_e\le K$, all data are at most $K^2$.

For the last statement, put $b=d$ and $F_v=\sum_ed^v_e\le K|U|$: minima and exact totals together force equality at every destination.
\end{proof}
The growing ratio of the two times in (c) is necessary: if all link times are positive and the largest is at most $R$ times the smallest, every plan is within a factor $R$ of the optimum, because every wave is non-empty. Next we keep the later waves destination-free, as in Theorem~\ref{thm:F}, but give them their own link times.

\begin{proposition}[Wave-specific later times]\label{prop:Shard}
Under availability (S) and demand regime (D$_1$), with $K$ part of the input, deciding whether $\OPT\le B$ is NP-complete in the strong sense. This holds even with one destination, positive supplies and capacities, and the two times $1$ and $2$.
\end{proposition}
\begin{proof}
Membership in NP is as in Theorem~\ref{thm:DH}. Let $G$ be a simple graph with $K\ge2$ vertices, none isolated, and let $S_v$ be the set of the edges at vertex $v$, so that a set of vertices is independent if and only if their sets $S_v$ are pairwise disjoint. Deciding whether $G$ has an independent set of size $k\le K$ is NP-complete, as the complements of independent sets are the node covers \citep[NODE COVER]{Karp1972} and isolated vertices can be deleted, lowering $k$ by their number. Take one destination with $b=0$, an origin $o_e$ with $a=u=1$ for each edge $e$, and a pool with $a=u=\sum_v|S_v|$. Wave $v$ has $F_v=|S_v|$ and time $1$ on the links from the origins $o_e$ with $e\in S_v$, and time $2$ on all other links. Every wave is non-empty, so a plan has value $2K-|P|$, where $P$ is the set of the waves of time $1$. A wave $v\in P$ takes one unit from every $o_e$ with $e\in S_v$, so the sets $S_v$, $v\in P$, are pairwise disjoint. Conversely, the waves of pairwise disjoint sets can take these units, and the other waves use the pool. Hence $G$ has an independent set of size $k$ if and only if $\OPT\le2K-k$. All numbers are at most $\max(2K,\sum_v|S_v|)$, which gives NP-completeness in the strong sense.
\end{proof}

\begin{corollary}[A fixed number of special waves]\label{cor:fixc}
Let $c$ of the later waves have destination minima, exact demands or own times, and let the others be destination-free and share $\tau$ (if there are none, put $\tau\equiv\infty$). For every fixed $c$, the problem is strongly polynomial with $K$ part of the input: an optimal integral plan, listed by its positive entries, or that none exists, is found with $O(|V|\prod_k|V_k|)$ maximum-flow computations on a network with $O(mn)$ nodes and arcs, plus $O(K\log K+(K+|V|)\prod_k|V_k|)$ further operations, where $k$ runs over wave~1 and the $c$ special waves.
\end{corollary}
\begin{proof}
If $F_k<\sum_jb^k_j$ for one of these $c+1$ waves, no plan exists. Otherwise fix their thresholds $\theta_k\in V_k$ and, in the network of Lemma~\ref{lem:F2}, give each of them its own nodes $d_j$ and $e$ with their arcs (for exact demands, only the arcs $d_j\to t$, of capacity $d^k_j$). The arcs into $t$ then have total capacity equal to the volume of these waves, so the integral flows that saturate them correspond one-to-one to the pairs of a joint plan of these waves at their thresholds and a matrix $w$ that fits beside it. With $x^1$ replaced by this joint plan, $F_1$ by its volume, $\theta_1$ by these thresholds and $C_r$ formed from the volumes of the other waves, the proofs of Lemmas~\ref{lem:F1} and~\ref{lem:F2} and of Theorem~\ref{thm:F} apply unchanged.
\end{proof}

\paragraph{Where tractability changes} With $b^k\equiv0$ for $k\ge2$, the model with minima of Theorem~\ref{thm:DH} is exactly that of Theorem~\ref{thm:F} with $\tau^1=\tau$. Under common times and with $K$ part of the input, the cases of Theorem~\ref{thm:F} (strongly polynomial) and Theorem~\ref{thm:DH} (strongly NP-hard) therefore differ only in the destination minima of the later waves.
On unboundedly many waves, such minima break the argument of Section~\ref{sec:F}, because
the units of a later wave are no longer interchangeable within $A(\theta_k)$; own times break it because the link sets of the waves need not be nested.

\paragraph{Minima on the total} In the hierarchical two-level models of Section~\ref{sec:lit}, both levels together meet the destination demands, each on its own links \citep[e.g.][Section~3]{SharmaVermaKaurDahiya2015}; in relief logistics, minima on the total over the waves (D$_\Sigma$) express needs that all waves may meet together. Supplies, capacities and minima then depend only on the total plan $w=\sum_kx^k$. Under common times the waves thus compete only for its fastest units, but, unlike in Lemma~\ref{lem:F2}, there need not be one $w$ that carries the largest volume on every $A(v)$ (example at the end of \ref{app:comb}). Proposition~\ref{prop:fixedK} does not apply, because $\FEAS(\theta)$ is in general not a maximum-flow problem. In \emph{Exact Perfect Matching}, a bipartite graph, some of whose edges are red, and a number $q$ are given, and the question is whether there is a perfect matching with exactly $q$ red edges.

\begin{proposition}[Minima on the total]\label{prop:comb}
Consider (C,D$_\Sigma$), that is, common times and, in place of the wave-1 minima, $\sum_k\sum_ix^k_{ij}\ge b_j$ $(j\in J)$.
\begin{enumerate}
\item[(a)] The problem is strongly polynomial for $K\le2$ and, with $K$ part of the input, if there are at most two distinct finite link times.
\item[(b)] For every fixed $K\ge3$, Exact Perfect Matching reduces in polynomial time to deciding whether $\OPT\le B$, even if the finite link times are $1$, $2$ and $3$, all supplies, capacities and minima are $1$, and all volumes are equal.
\item[(c)] With $K$ part of the input, deciding whether $\OPT\le B$ is NP-complete in the strong sense, even if all supplies, capacities and minima are $1$ and every wave ships two units.
\end{enumerate}
\end{proposition}
The proof is in \ref{app:comb}; it encodes exact numbers by subdivided edges and additional isolated links, as \citet{ElMaaloulyWulf2022} do for another matching problem. Exact Perfect Matching can be solved in randomised polynomial time \citep{MulmuleyVaziraniVazirani1987}, so (b) is not an NP-hardness result; a deterministic polynomial-time algorithm is claimed in an unrefereed preprint \citep{Du2026}. By (b), such an algorithm for the problem with one fixed $K\ge3$ would give one for Exact Perfect Matching; we claim no converse. If all supplies, capacities and minima are $1$ and $m=n=\sum_kF_k$, the problem is a time-minimising assignment problem whose origins are divided among $K$ levels of prescribed sizes. For $K=2$ it is the bilevel time-minimising assignment problem, for which, as \citet[p.~3]{ZhangXie2025} report, Sonia and Puri (in 2006) gave a polynomial algorithm, and $\FEAS(\theta)$ is a perfect matching problem with one restriction, solved by \citet[Section~3]{ItaiRodehTanimoto1978}; \citet[p.~24]{ZhangXie2025} report that transportation problems of this kind with more than two levels had not been studied. In their model every pair is available; parts~(b) and~(c) extend to this case, because all other pairs may be given the time $B+1$, so that a plan which uses one has a value above $B$. In (c), two units per wave is the least possible: if every $F_k\le1$, the objective is the total time of all units, and one minimum-cost flow solves the problem. Without common times, (a) would put Exact Perfect Matching in~P: let the links be the edges of a bipartite graph with two parts of $p$ nodes, let all supplies, capacities and minima be $1$, $F=(q,p-q)$ with $0<q<p$ (the cases $q=0$ and $q=p$ are perfect matching problems), and let the red edges have time $1$ in wave~1 and $2$ in wave~2, the others $2$ and $1$. Then $\OPT\le2$ if and only if some perfect matching has exactly $q$ red edges. Without integrality of the shipments, the optimal value can be smaller already for $K=3$ (end of \ref{app:comb}).

\section{The price of decoupling}\label{sec:pod}

Waves may also be planned one at a time, for example when later volumes are confirmed only after the first wave has been dispatched. In such \emph{sequential planning}, the waves are processed in an order $\pi$ with $\pi(1)=1$; wave $\pi(r)$ minimises its own completion time on the supplies and capacities left by waves $\pi(1),\dots,\pi(r-1)$, with ties broken arbitrarily, and earlier waves are never revised. Let $\SEQ_\pi$ be the value obtained, $+\infty$ if some wave is infeasible; for $0<\OPT<\infty$, the ratio $\SEQ_\pi/\OPT$ is the \emph{price of decoupling}; if finite, it is one more than the price of sequentiality of \citet[Definition~4]{SchieweSchoebel2022}. Let $\Kp=|\{k:F_k>0\}|$.

\begin{theorem}[Sequential planning]\label{thm:pd1}
Assume (C$_1$,D$_1$) with $\tau^1\ge\tau$, that is, every link that wave~1 may use is available to the later waves at no greater time (in particular, common times). Let $x^*$ be any jointly feasible plan, with wave times $T^*$, let $\pi$ be an order with $\pi(1)=1$, and let $M_r=\max_{r'\le r}T^*_{\pi(r')}$. Under every tie-breaking rule:
\begin{enumerate}
\item[(a)] sequential planning never becomes infeasible;
\item[(b)] wave $\pi(r)$ receives a time of at most $M_r$;
\item[(c)] $\SEQ_\pi\le\sum_{r:F_{\pi(r)}>0}M_r\le\Kp\max_kT^*_k\le\Kp\cdot\OPT\le K\cdot\OPT$, where the last two inequalities take $x^*$ optimal;
\item[(d)] if $x^*$ is optimal and $T^*_{\pi(1)}\le\dots\le T^*_{\pi(K)}$, then $\SEQ_\pi=\OPT$.
\end{enumerate}
\end{theorem}
\begin{proof}
(a), (b): We use induction on $r$. For $r=1$, the plan $x^{*1}$ is feasible for wave~1. For $r\ge2$, let $A=\{(i,j):\tau_{ij}\le M_r\}$ and $U_i=\sum_{j:(i,j)\in A}u_{ij}$. By induction the earlier waves have times at most $M_r$, so they use only links of $A$ (wave~1 because $\tau\le\tau^1$); let $y_i$ be their total volume at origin $i$, so that $\sum_iy_i=\sum_{r'<r}F_{\pi(r')}$. Origin $i$ can send exactly $\min(a_i,U_i)-y_i\ge0$ more units on $A$, split among its links in any way that their residual capacities allow. Waves $\pi(1),\dots,\pi(r)$ of $x^*$ also use only links of $A$, so $\sum_{r'\le r}F_{\pi(r')}\le\sum_i\min(a_i,U_i)$. Hence $F_{\pi(r)}\le\sum_i(\min(a_i,U_i)-y_i)$, and wave $\pi(r)$, which has no destination requirements, fits into the residual within time $M_r$.

(c), (d): A wave with $F=0$ receives time $0$, so (c) follows from (b), since $\max_kT^*_k\le\sum_kT^*_k$.
In (d), $M_r=T^*_{\pi(r)}$, so $\SEQ_\pi\le\OPT$, and a complete sequential plan is jointly feasible.
\end{proof}
Part~(a) needs only that every link that wave~1 may use is available to the later waves: in the proof, take for $A$ all links with $\tau_{ij}<\infty$.

\begin{theorem}[Tightness and limits]\label{thm:pd3}
\begin{enumerate}
\item[(a)] For every $K\ge2$, the supremum of $\SEQ_\pi/\OPT$ over the instances with common times, destination-free later waves and $0<\OPT<\infty$ is $K$, even under the most favourable tie-breaking.
\item[(b)] If a single link is faster for wave~1 than for the later waves, $\SEQ_\pi/\OPT$ can be arbitrarily large, and if a single link is available to wave~1 only, sequential planning can be infeasible although the instance is feasible, under every tie-breaking rule.
\end{enumerate}
\end{theorem}
\begin{proof}
For integers $K,L\ge2$ and $L\le M\le\infty$, let origins $1,2,3$ have supplies $K-1$, $K-1$, $1$, destinations $1,2$ minima $K-1$, $1$, and $F=(K,1,\dots,1)$; the only links, $(1,1)$, $(2,1)$ and $(3,2)$, have capacities $K-1$, $K-1$, $1$ and wave-1 times $1$, $L$, $L-1$, and the later waves have the same times except $M$ on $(2,1)$. Let $G(K,L)$ be the instance with $M=L$. Wave~1 sends $K-1$ units to destination~$1$ and one to destination~$2$. Its only plan with $T_1=L-1$, the least possible time, exhausts origins $1$ and $3$, so every later wave must use $(2,1)$, and $\SEQ_\pi=L-1+(K-1)M$ whatever the order and tie-breaking. If $T_1\ge L$, the value is at least $L+K-1$, since all times are at least $1$; this is attained when wave~1 uses $(2,1)$ and $(3,2)$ and the later waves use $(1,1)$. As $(K-1)(M-1)\ge1$, $\OPT=L+K-1$. (a) For $M=L$, $\SEQ_\pi/\OPT=(KL-1)/(L+K-1)$ tends to $K$ as $L\to\infty$, and it is at most $K$ by Theorem~\ref{thm:pd1}(c). (b) Take $L<M<\infty$ with $M\to\infty$, and $M=\infty$, respectively. In the first case the other pairs $(i,j)$ may also be links, with any capacities and time $M$ in every wave: neither value changes.
\end{proof}
With positive link times and $\Kp\ge2$, the bound $\SEQ_\pi\le\Kp\cdot\OPT$ of Theorem~\ref{thm:pd1}(c) is strict whenever an optimal plan exists, since $\max_kT^*_k<\sum_kT^*_k$ for an optimal $x^*$. With zero times it can be attained for every $K\ge2$: let $K-1$ origins with time-$0$ links and $K$ origins with time-$5$ links to one destination with $b=0$ have unit supplies and capacities, and let $F=(K,1,\dots,1)$. Then $\OPT=5$, but if wave~1 takes all time-$0$ links, $\SEQ_\pi=5K$. Theorem~\ref{thm:pd1} does not extend to (C,D$_\Sigma$), where the last wave must meet what is left of the minima: let three origins have unit supplies and links $(1,1)$, $(1,2)$, $(2,2)$, $(3,1)$ of capacity $1$ and times $1$, $2$, $L\ge8$, $2$, and let $b=(0,1)$ and $F=(1,1)$. Then $\OPT=4$ (links $(1,2)$ and $(3,1)$), but the unique fastest first wave uses $(1,1)$, after which the second must use $(2,2)$, for a total of $1+L>K\cdot\OPT$; without the link $(2,2)$ the second wave is infeasible.

\paragraph{Managerial reading} If the later waves only ship committed volume, all over the same lanes with the same times, and no lane is faster for the first wave or reserved to it, for example when some lanes open late, planning wave by wave succeeds whenever a joint plan exists, costs at most the number of non-empty waves times the optimum, and loses nothing if the wave times of some optimal plan do not decrease along the planning order. The loss can still be large: on the synthetic common-time instances of Section~\ref{sec:comp_pod}, of at most $10^4$ links, it was 24\% or 10\% on average, depending on the tie-breaking rule (less on the larger ones), and in $G(10,1000)$ finishing the first wave one time unit earlier raises the total from 1{,}009 to 9{,}999. If one lane is faster for the first wave, the cost guarantees can fail, and if one is reserved to it, for example for pre-positioned stock usable only initially, feasibility is not guaranteed either; joint optimisation remains tractable (Theorem~\ref{thm:F}), also when a fixed number of later waves have destination requirements or own times (Corollary~\ref{cor:fixc}).

\section{Computational study}\label{sec:comp}

\subsection{Experimental set-up}\label{sec:comp_setup}
Throughout this section, ``the optimum'' and $\OPT$ denote the value returned by TF-fast (Section~\ref{sec:impl}). On identical instances we compare TF-fast (and, for the ablation, variants of it) with IBM ILOG CPLEX~22.2 on the compact mixed-integer linear programming (MILP) formulation below (one thread unless stated, fixed seed, default parameters except zero gap and integrality tolerances, so that `optimal' means optimality proved with zero gap); with TE and TE$_{\mathrm{sym}}$, a threshold-enumeration baseline described below; with a Python reference implementation of the algorithm of Theorem~\ref{thm:F} (with lower bounds in place of the arcs into $t$ of Lemma~\ref{lem:F2}); and, for $K=2$, with CJ2 (corner jumping), which searches the staircase of feasible threshold pairs with a maximum-flow oracle, and Algorithm-C of \citet{KaurJainSharmaDahiya2024} (Alg.-C). All methods except CPLEX are our implementations; the original authors' codes were not available.

\paragraph{Compact MILP} For each wave $k$, binaries $y_{k1}\ge y_{k2}\ge\cdots$ open the positive elements $v^k_1<v^k_2<\cdots$ of $V_k$ (with $v^k_0=0$), $\theta_k=\sum_q(v^k_q-v^k_{q-1})\,y_{kq}$, and $x^k_{ij}\le\min(u_{ij},a_i)\,y_{kq}$ for every link with $\tau^k_{ij}=v^k_q>0$; with \eqref{eq:shared}--\eqref{eq:totals}, integral $x\ge0$ and no variable for an unavailable link, the model minimises $\sum_k\theta_k$. For a fixed plan $x$, the least feasible $y$ opens exactly the levels up to $T_k(x)$, so the optimum of the model is $\OPT$. The model is not strengthened (supplementary material, Section~S1.3).

\paragraph{Threshold enumeration} TE decides $\FEAS(\theta)$ by one cold-start maximum flow on the network of Lemma~\ref{lem:FO}, simplified for destination-free waves, and searches $V_1\times V^{K-1}$ depth-first, with lower bounds, incumbent pruning and a two-pointer staircase over the last two coordinates. It skips only vectors that are infeasible or no better than the incumbent, so by Lemma~\ref{lem:F0} it returns $\OPT$, with $O(|V_1|\,|V|^{K-2})$ oracle calls for $K\ge3$ and $|V|\ge2$ (at most $|V_1|\,|V|^{K-3}$ prefixes, each completed by a staircase of $O(|V|)$ calls). TE$_{\mathrm{sym}}$ also sorts the later thresholds like the volumes, which loses nothing: swapping two later thresholds whose order disagrees with that of their volumes does not increase the prefix sums $C^\pi_r$ of Lemma~\ref{lem:F1}.

\paragraph{Instances and timing} The synthetic families (supplementary material, Section~S1.1) are U (uniform), SP (sparse), GEO (Euclidean times), HL (heavy load), S1H (heavy first wave), T (tight), D (three time levels), S1R (first-wave-specific routes), INF (infeasible), and two adversarial families (all times distinct; equal volumes); we also use twelve instances $G(K,L)$ (proof of Theorem~\ref{thm:pd3}) and the five published instances of \citet{XieLi2022}. The runs were made one at a time, each in a fresh process, on an Apple M4 computer (10 cores, 16\,GB; software, repetition rule and time limits: supplementary material, Section~S1.3). Times are medians over repeats of the compiled call of TF-fast and TE and of the optimisation call of CPLEX, without data conversion and sorting of the link times (TF-fast, TE), the split of $w$ (TF-fast) or model construction (CPLEX), but of the whole call, set-up included, of the other methods. The threshold-enumeration, sequential-planning and adversarial runs form a second series (all others the first), during part of which light single-thread jobs ran on the same machine: its threshold-enumeration ratios should be read to about one significant figure, and we use none of its sequential-planning run times; the oracle-call counts of the solved runs are unaffected.

\paragraph{Runs and agreement between methods} All 2{,}859 runs on the synthetic and published instances ended without error (those on the instance with real geography are separate; supplementary material, Section~S1.2). Every plan returned by TF-fast, TE, TE$_{\mathrm{sym}}$, CPLEX or a sequential rule (2{,}736 runs) was checked for feasibility and integrality by a program that shares no code with the solvers, which also confirmed the reported value except for the incumbents of time-limited runs; CJ2, the Python reference and Alg.-C return no plan. No two methods that solved an instance disagreed; fifteen earlier CJ2 runs, which disagreed because of an error in our conversion of missing links, had been repeated after its correction (supplementary material, Section~S1.3). Of the 882 instances, 151 (three of them infeasible) were also solved by CPLEX or TE, which do not use Theorem~\ref{thm:F}; 18 only by the Python reference, an independent implementation of the same algorithm; and 35, all with $K=2$, only by CJ2, whose exactness we have not proved. The other 678 were solved only by TF-fast and its variants: on 634 of them no other exact method was run, and on 44 CPLEX or threshold enumeration was stopped by its time limit. They include every instance larger than $200\times200$ with $K\ge3$, every instance with $K\ge10$ except nine of the $3\times2$ instances $G(K,L)$, and 474 of the 540 instances of Section~\ref{sec:comp_pod}, among them all of the families S1H, T, D, S1R and equal volumes. All 882 outcomes, these included, are certified: a checker that shares no code with the solvers accepted, in exact integer arithmetic, their stored certificates (plans and cuts in the networks $N_r$ of the proof of Lemma~\ref{lem:F2} that exclude smaller values, or proofs of infeasibility); it uses the optimality argument of the proof of Theorem~\ref{thm:F}, not the theorem (supplementary material, Section~S1.5). In the 39 CPLEX and 22 threshold-enumeration runs stopped by the time limit, every CPLEX lower bound is at most, and every incumbent at least, the optimum (supplementary material, Sections~S2.1 and~S2.2). The optima of the five published instances are the published ones. In separate checks, the build of TF-fast used in the 2{,}859 runs agreed with exhaustive enumeration and CPLEX on 1{,}200 random instances with at most nine links, and with CPLEX on 700 others of $3\times3$ to $15\times15$ (supplementary material, Section~S1.3).

\subsection{Scaling and comparison with CPLEX}\label{sec:comp_scale}
Table~\ref{tab:sizeshort} reports run times for $K=5$. At $1000\times1000$ ($10^6$ links, except about $1.1\times10^4$ in the sparse family SP and $8\times10^5$ of positive capacity in D), the slowest single instance took 38.9\,s (HL) and the peak resident memory of the whole process was at most 674\,MiB. At this size the optimal thresholds of U, S1H, T and GEO are among the lowest times (the optimum is at most 91, against at least 950 in SP and HL), and every non-empty wave of D has time 1, the least of three, so in these five families most links are never used.

The compact MILP has about $10^6$ non-zeros at $200\times200$ and $K=5$ ($8\times10^5$ in D, $6.5\times10^4$ in SP). In the first series (sizes up to $200\times200$; limit 300\,s, but 600\,s on the five published instances and one hour in two runs), CPLEX with one thread solved 36 of its 37 runs with $K=2$, 31 of its 62 runs with $K=5$, none of them of family HL or T, and none of its four runs with $K\in\{10,20\}$, all at $200\times200$. On the 64 of these 67 runs whose instance is feasible, TF-fast was 35 to $2.0\times10^4$ times faster, with a geometric mean of $549\times$ and a median of $412\times$ (27 to $2.0\times10^4$, $529\times$ and $412\times$ with the set-up of both methods; supplementary material, Section~S1.3). These figures cover only the runs that CPLEX solved; on the twelve $3\times2$ instances $G(K,L)$ (supplementary material, Section~S2.3) the ratio is 6 to 138.

Given one hour on two instances with $K=5$ that it had not solved in 300\,s, CPLEX proved optimality on U $100\times100$, after 1{,}824\,s of computing time with one thread (the ratio $2.0\times10^4$ above; supplementary material, Section~S1.3) and 153\,s with ten, but not on HL $100\times100$, where one and ten threads left the intervals $[1582.6,1589]$ and $[1583.2,1588]$ around the TF-fast optimum 1587. Every time-limited CPLEX run ended without an incumbent or with a relative gap of at least 0.3\%, so the zero gap tolerances were not binding. The scaling runs fix $K=5$ and have at most 1{,}000 distinct times (with all times distinct, the time grows faster than $mn$: supplementary material, Section~S2.3), the runs of Section~\ref{sec:comp_sens} on $K$ and on the number of distinct times fix $200\times200$, and no instance larger than $500\times500$ was run with $K>5$ (further tables: supplementary material, Section~S2).

\begin{table}[t]\centering\footnotesize
\caption{TF-fast time (median seconds, $K=5$, times in $[1,1000]$, three replicates). Families: Section~\ref{sec:comp_setup}; slope: log--log fit of time against $mn$ ($50^2$ to $1000^2$); CPLEX: 300\,s limit, 1 thread, scheduled up to $200\times200$ (there one replicate).}\label{tab:sizeshort}
\begin{tabular}{lrrrll}\toprule
Family & $200^2$ & $500^2$ & $1000^2$ & slope in $mn$ & CPLEX solved \\\midrule
U   & 0.29 & 1.05 & 3.01 & 0.77 & $50^2$: 2/3, $100^2$: 1/3, $200^2$: 0/1 \\
SP  & 0.06 & 0.15 & 0.25 & 0.54 & all up to $200^2$ (medians 33--285\,s) \\
GEO & 0.45 & 2.61 & 9.14 & 0.89 & $50^2$: 1/3; none larger \\
HL  & 0.72 & 3.61 & 21.2 & 0.94 & none \\
S1H & 0.27 & 1.10 & 2.85 & 0.72 & $50^2$: 3/3, $100^2$: 2/3; none at $200^2$ \\
T   & 0.74 & 4.36 & 14.5 & 0.91 & none \\
D   & 0.009 & 0.064 & 0.25 & 1.01 & all ($\le3.8$\,s) \\\bottomrule
\end{tabular}
\end{table}

\subsection{Threshold enumeration versus TF-fast}\label{sec:comp_te}
Table~\ref{tab:te} summarises 72 instances (families U, HL, GEO and SP; sizes $20^2$, $50^2$ and $100^2$; $K\in\{2,3,5\}$; two replicates; integer times in $[1,100]$; selected cells: supplementary material, Section~S2.2). With two waves, where the staircase needs about as many oracle calls as there are distinct times, TE solves every instance and is only 2.9--11 times slower than TF-fast. With more waves the median number of calls, and the slowdown with it, grows steeply: at $K=5$, both variants reach the limit on all six HL instances; TE$_{\mathrm{sym}}$ needs about a third of the calls but does not remove the growth.
The growth depends on the family: on U at $100\times100$, TE needs about 140 calls at $K=5$ and is only 9 times slower than TF-fast, and on U and GEO its ratio at $K=5$ is several times smaller at $100\times100$ than at $20\times20$ and $50\times50$. It also depends on the number of distinct times: on HL $50^2$, both variants solve $K=3$ and $K=5$ with 5 or 20 distinct times (about 4 to $2\times10^3$ times slower than TF-fast), whereas with about 910 every run times out. TE uses cold-start flows; warm starts would reduce its constants, but not its number of oracle calls.

\begin{table}[t]\centering\footnotesize
\caption{Threshold enumeration (TE) and its sorted variant (TE$_{\mathrm{sym}}$) against TF-fast (U, HL, GEO, SP; $20^2$--$100^2$; 70--101 levels; 100\,s limit): geometric mean and range of $t(\text{TE})/t(\text{TF-fast})$ on the solved instances (second series: to be read to about one significant figure), and median number of oracle calls (for runs stopped by the limit, the calls made before it). On the six unsolved instances the ratio is at least 774. At $K=2$ and $3$, TE$_{\mathrm{sym}}$ has the same geometric means and median calls as TE.}\label{tab:te}
\begin{tabular}{@{}lrrrrr@{}}\toprule
Method & $K$ & solved & gm ratio & range & calls \\\midrule
TE & 2 & 24/24 & 5.2 & 2.9--11 & 102 \\
TE & 3 & 24/24 & 21 & 2.5--310 & 530 \\
TE & 5 & 18/24 & 330 & 8.6--$1.2\times10^{4}$ & $\ge$24{,}790 \\
TE$_{\mathrm{sym}}$ & 5 & 18/24 & 94 & 9.3--$1.9\times10^{3}$ & 7{,}402 \\\bottomrule
\end{tabular}
\end{table}

\subsection{Number of waves, number of distinct times, and two-stage methods}\label{sec:comp_sens}
On HL at $200\times200$, the median time grows from 0.08\,s at $K=2$ to 21\,s at $K=200$ and 26\,s at $K=1000$, and on SP it stays below 0.6\,s
(supplementary material, Section~S2.3):
the number of flow computations in Theorem~\ref{thm:F} does not depend on $K$, but the accelerated search locates each of the up to $\min(K-1,|V|)$ distinct crossings separately. With $|V|=6$, HL $200\times200$ with $K=10^4$ takes 0.07\,s. As the number of distinct times grows from 2 to about $10^4$ (HL, $200\times200$, $K=5$), the time of the default grows from 0.02\,s to 1.7\,s and that of the linear-crossing variant to 19\,s; with all times distinct, the latter is faster on all 16 instances (at $300\times300$ and $K=50$, 10.6\,s against 22.7\,s), and at $50\times50$ and $K=5$ neither CPLEX (120\,s) nor TE$_{\mathrm{sym}}$ (100\,s) proved optimality, whereas TF-fast took 0.04\,s.

For $K=2$ neither TF-fast nor CJ2 dominates: TF-fast is faster on SP (geometric mean $35\times$; $28\times$ if its set-up is counted, as that of CJ2 is) and HL ($2.4\times$), CJ2 on U ($1.7\times$ on average, up to $4\times$) and GEO, with an advantage that grows with size up to $500\times500$ (about $4\times$ and $2\times$) and is somewhat smaller at $1000\times1000$ (about $2.8\times$ and $1.6\times$). CJ2 is Python code calling a compiled maximum-flow routine, so these ratios also reflect implementation differences. Alg.-C returned the TF-fast value on the eleven small instances on which it was run, on each of which TF-fast takes under 1\,ms.

\paragraph{Ablation} Within the same C++ code (36 instances of GEO, HL and S1H at $200^2$ and $500^2$, $K\in\{5,10\}$, geometric means; supplementary material, Section~S2.4), and within the ascending scan of $V_1$, the bounds and pruning of A6 save $120$--$190\times$ on GEO and S1H but only $5\times$ on HL; A9 is faster than that scan by a factor of $12$ ($35$ with linear crossings) on HL but slower by $2.3$--$2.9$ ($1.5$--$1.9$) on GEO and S1H. The default (A4 with A9, which was added after pilot runs on HL) has the shortest worst-case run time (19.9\,s; linear crossings with A9: 26.4\,s) but is not uniformly best: on GEO and S1H the best variant was on average up to $4\times$ (per instance up to $5\times$) faster, and the linear-crossing variant was faster on 89 of the 105 scaling instances of Section~\ref{sec:comp_scale}.

\subsection{Joint versus sequential planning}\label{sec:comp_pod}
We compared TF-fast with two sequential rules. Both process the waves chronologically, each wave minimising its own completion time on the residual network, and differ only in the tie-break. SEQ$_{\min}$ (``fastest lanes first'') gives wave~1 a minimum-time plan of minimum ton-hours $\sum_{i,j}\tau^1_{ij}x^1_{ij}$, SEQ$_{\max}$ (``keep the fast lanes for later'') one of maximum ton-hours, both found by linear programming (integral vertices). A later wave fills the links of at most its minimum time greedily, in non-decreasing (SEQ$_{\min}$) or non-increasing (SEQ$_{\max}$) order of time (supplementary material, Section~S1.4). The rules do not determine the plan completely: several wave-1 plans may attain the tie-break optimum, so that the plan returned, and hence the later waves, may depend on the linear-programming solver used, and the value of SEQ$_{\max}$ can also depend on the order in which links of equal time are filled: with origins of supplies $1$ and $2$, the first with links of capacity $1$ and times $1$ and $5$ to two destinations, the second with a link of capacity $2$ and time $5$ to the second destination, $b=0$ and $F=(0,2,1)$, it is $6$ or $10$. Single values and counts below are therefore those of the plans computed.

Table~\ref{tab:seq} summarises 540 instances: nine families, sizes $20^2$--$100^2$, $K\in\{2,3,5,10\}$, five replicates, integer times in $[1,100]$ (results by family and size: supplementary material, Section~S2.5). On the 480 common-time instances, sequential planning was never infeasible, as Theorem~\ref{thm:pd1}(a) guarantees, and the bound of Theorem~\ref{thm:pd1}(c) held in all 960 runs. On average, SEQ$_{\min}$ and SEQ$_{\max}$ were 24\% and 10\% above the optimum. The mean loss grows with $K$ (from 10\% at $K=2$ to 44\% at $K=10$ for SEQ$_{\min}$, from 5\% to 17\% for SEQ$_{\max}$) and falls with the size (28\%, 25\% and 19\% for SEQ$_{\min}$ and 12\%, 10\% and 7\% for SEQ$_{\max}$ at $20^2$, $50^2$ and $100^2$), except that it is larger at $100^2$ than at $20^2$ in family T (under both rules) and, under SEQ$_{\max}$, at $K=2$; the largest ratios stay far below the worst-case factor $K$, and family D, with three time levels, shows no loss. On all 540 instances SEQ$_{\max}\le$ SEQ$_{\min}$, strictly on 382; this is an empirical regularity of these families, not a theorem, and SEQ$_{\max}$ is itself up to 87\% above the optimum.
Family S1R only makes some links unavailable to wave~1, so $\tau^1\ge\tau$ and Theorem~\ref{thm:pd1} covers it.

\begin{table}[t]\centering\footnotesize
\caption{Sequential versus joint planning (families U, SP, GEO, HL, S1H, T, D and the equal-volume adversarial family with common times, and S1R; $20^2$--$100^2$, five replicates; every instance is jointly feasible, and no sequential plan was infeasible). ``$>$OPT'': number of instances with $\SEQ>\OPT$; mean and max of $\SEQ/\OPT$.}\label{tab:seq}
\begin{tabular}{lrrrrrrr}\toprule
 & & \multicolumn{3}{c}{SEQ$_{\min}$ (fastest lanes first)} & \multicolumn{3}{c}{SEQ$_{\max}$ (keep fast lanes)} \\\cmidrule(lr){3-5}\cmidrule(lr){6-8}
Instances & inst. & $>$OPT & mean & max & $>$OPT & mean & max \\\midrule
common times, $K=2$  & 120 & 73  & 1.103 & 1.364 & 61  & 1.052 & 1.200 \\
common times, $K=3$  & 120 & 95  & 1.169 & 1.600 & 80  & 1.066 & 1.375 \\
common times, $K=5$  & 120 & 104 & 1.246 & 1.967 & 94  & 1.093 & 1.469 \\
common times, $K=10$ & 120 & 105 & 1.440 & 2.674 & 101 & 1.171 & 1.870 \\
all common-time      & 480 & 377 & 1.240 & 2.674 & 336 & 1.095 & 1.870 \\
S1R                  & 60  & 57  & 1.254 & 1.765 & 46  & 1.076 & 1.314 \\\bottomrule
\end{tabular}
\end{table}

\paragraph{An instance with real geography} On an instance with real geography and synthetic logistic parameters, from five relief hubs to the capitals of the 48 economies of sub-Saharan Africa (supplementary material, Section~S1.2; $K\in\{2,3,4,6,10\}$, with and without 24 extra hours from two hubs in wave~1), SEQ$_{\min}$ is 14--79\% above the optimum: with common times the optimum is 20, 24, 28, 36 and 53 hours, and SEQ$_{\min}$ needs 26, 34, 44, 61 and 95. The optimal plans and SEQ$_{\min}$ both give the first wave its least time, 15 hours, set by the fourth-fastest lane to Abuja, whose minimum needs four lanes; but every first wave of minimum ton-hours at that time exhausts the stock of Accra. With the extra hours all these values are 24 hours larger. SEQ$_{\max}$ attains the optimum in these ten runs, but in a one-at-a-time sensitivity analysis it exceeds it in 8 of the 44 feasible runs, by up to 62.5\% (with the plans that our solver returned; tied plans give smaller or larger figures). In all ten optimal plans the later waves leave only from Accra, the only hub with links of at most 5\,h, for nearby capitals, whatever the needs there.

\section{Conclusions and limitations}\label{sec:concl}
\paragraph{Results} Neither an unbounded number of waves nor the sum-of-bottlenecks objective causes hardness by itself: with $K$ part of the input, the problem is strongly polynomial when the later waves are destination-free and share their link times, and strongly NP-hard when they have their own times or, already under common times, when every wave carries destination minima or exact demands; for every fixed $K$ these variants are polynomial. Under common times, minima on the total over the waves leave the problem strongly polynomial for two waves, make it at least as hard as Exact Perfect Matching for every fixed $K\ge3$, and strongly NP-hard with $K$ part of the input.
When the later waves are destination-free and share their link times, sequential planning with a first wave nowhere faster is feasible whenever joint planning is and loses at most the tight factor $\Kp$; without the condition on the first wave it can be arbitrarily worse or infeasible.
On synthetic common-time instances with up to $10^4$ links its mean loss was 24\% and 10\% under the two tie-breaking rules tested; on average it grew with $K$ and fell with the size under both.

\paragraph{Limitations} Nothing ties a destination-free later wave to needs: its whole volume may go over the fastest lanes. If every later wave must meet needs, every wave has destination requirements, the case that Theorem~\ref{thm:DH} shows to be strongly NP-hard when $K$ is part of the input; a fixed number of such waves keeps the problem polynomial (Corollary~\ref{cor:fixc}). If, under common times, only all waves together must meet the needs, the problem is that of Proposition~\ref{prop:comb}. The computational evidence concerns only (C$_1$,D$_1$) and comes from synthetic families
and one instance with real geography and synthetic logistic parameters,
run on one machine; apart from 150 small random checks, all instances have $\tau^1\ge\tau$; in the comparison, CPLEX was run on one unstrengthened formulation, with one thread except in two runs. The reported optima are the values returned by TF-fast, whose accelerations are proved exact but whose code is tested, not formally verified: on 678 of the 882 instances, including 474 of the 540 of Table~\ref{tab:seq}, no other method solved the instance, and on only 151 did CPLEX or TE, which do not use Theorem~\ref{thm:F}, reproduce the value. All 882 outcomes are, however, certified by a checker that is likewise only tested (Section~\ref{sec:comp_setup}).

\paragraph{Not treated here} The classification of Table~\ref{tab:map} is not complete. The algorithm of Corollary~\ref{cor:fixc} is polynomial for every fixed number $c$ of special later waves, but its exponent grows with $c$; for exact demands of $0$ or $1$ and common times, the problem is W[SAT]-hard in the number of waves \citep[Theorem~9; see Section~\ref{sec:lit}]{FriemelHoitzKeldenichSchmidt2026}, so that an exponent independent of~$c$ is not to be expected. For the problem of Theorem~\ref{thm:DH} we determine neither the best approximation ratio as a function of $K$ nor, for bounded time ratios, the best constant (a constant factor is then trivial, but unless P$=$NP there is no polynomial-time approximation scheme, by Theorem~\ref{thm:DH}(b)); nor do we treat the approximability of the problems of Propositions~\ref{prop:Shard} and~\ref{prop:comb}, (D$_\Sigma$) with other than common times beyond the example after Proposition~\ref{prop:comb}, or (C,D$_\Sigma$) with a fixed number $K\ge3$ of waves beyond Proposition~\ref{prop:comb} and the remarks after it.

\appendix
\section{Exactness of the accelerations}\label{app:accel}
The implementation uses one static copy of the network $N$ of Lemma~\ref{lem:F2} for all $\theta_1$ (A1). Infinite capacities become a number $\mathrm{BIG}>\sum_ia_i$, which no flow on an arc reaches; the arcs $\ell_{ij}\to d_j$ and the level arcs are switched on and off through their capacities, the open levels always being a prefix $v_0,\dots,v_r$ of $V$; and instances with $F_1<\sum_jb_j$ are rejected first. By the proof of Lemma~\ref{lem:F2}, ($*$) augmenting \emph{any} integral flow of $N_r$ with $t$-inflow $F_1$ along simple $s$--$z$ paths until none remains gives the $z$-inflow $\Phi_{\theta_1}(v_r)$, keeps the $t$-inflow and lowers no level-arc flow. Targets and crossings are $C_q$ and $s^*_q$, $q=1,\dots,K-1$ (Definition~\ref{def:phi}).
\begin{itemize}
\item \textbf{A1, A2} (one network, warm augmentation). Levels are opened in increasing order, one or several at a time, and the current flow is augmented by Dinic's algorithm, which computes exact integral maximum flows \citep{Dinic1970}; by~($*$), neither the starting flow nor the number of levels opened at a time affects $\Phi$. Arcs are switched off only together with the flow they carry.
\item \textbf{A3} (flow computations that cannot change $\Phi$ are skipped). Searches never leave $z$, so opening arcs into $z$ does not change which other nodes they reach from $s$. After a phase that ended without an augmenting path, a new one thus exists if and only if a newly opened $\lambda_v$ lies in the set reached by the last search (the reachable set); otherwise the flow computation is skipped.
\item \textbf{A4} (binary search with rollback). $\Phi_{\theta_1}$ is non-decreasing on $V$, so each crossing $s^*_q$ can be found by binary search; a probe opens the levels up to the middle of the remaining range and augments. Its $z$-inflow, compared with the later targets, also narrows their ranges. A probe that misses its target is kept; one that reaches it is undone exactly: flow, open levels and $\Phi$ are restored, and the reachable set of A3 is discarded unless the probe made no flow computation. A later target $C_{q'}\le\Phi_{\theta_1}(s^*_q)$ has $s^*_{q'}=s^*_q$.
\item \textbf{A5} (early stop). Augmentation stops at the $z$-inflow $C_{\max}=\sum_{k\ge2}F_k$, which no target exceeds, so it ends at $\min\{\Phi_{\theta_1}(v_r),C_{\max}\}$, which decides every comparison with a target.
\item \textbf{A6} (bounds across $\theta_1$). A larger $\theta_1$ enlarges the set of admissible pairs, so each $s^*_q(\theta_1)$ is non-increasing in $\theta_1$. Crossings at other values of $\theta_1$ therefore bound $s^*_q(\theta_1)$ from both sides, and determine it when the bounds coincide; and $\theta_1+\sum_qs^*_q(\max V_1)$ is a lower bound at $\theta_1$ and at all larger values.
\item \textbf{A7} (warm start of wave~1). In the ascending scan, the wave-1 flow stays valid when $\theta_1$ grows, since arcs are only added, and the $s$--$t$ augmentation resumes from it until its value is $F_1$. Later-wave flow is created only after that; removing it link by link leaves a valid wave-1 flow, by conservation at $\ell_{ij}$.
\item \textbf{A8} (grouped final pass). The final pass opens the levels in groups that end at the crossings. After the group ending at $s^*_q$ the $z$-inflow is $\Phi_{\theta_1}(s^*_q)$ or $C_{\max}$, so at least $C_q$, and level arcs lose no flow afterwards; the final $w$ thus meets the condition of Lemma~\ref{lem:F1}(b).
\item \textbf{A9} (interval branch-and-bound over $\theta_1$). Call $\theta_1$ feasible if wave~1 is feasible at it and all $s^*_q(\theta_1)$ are finite. Feasibility is monotone in $\theta_1$, and $S(\theta_1)=\sum_qs^*_q(\theta_1)$ is non-increasing. The search evaluates $\max V_1$ (if it is infeasible, so is the instance) and finds the least feasible $\theta_1$ by bisection. A point strictly between consecutive evaluated feasible points $l<h$ is dominated by $l$ if $S(l)=S(h)$, and otherwise has value at least $l^++S(h)$, where $l^+$ is the successor of $l$ in $V_1$; the interval is discarded if this is at least the incumbent, and bisected if not. So no unevaluated $\theta_1$ beats the incumbent. Every evaluation starts from the zero flow (A7 is not used).
\end{itemize}
\paragraph{Number of flow computations} An evaluation makes one wave-1 computation and, for each of the at most $\min(K-1,|V|)$ distinct crossings, one computation that opens the levels below its lower bound, one per probe and one that opens the levels up to the crossing, $O(\log(|V|+1))$ in all; the final pass makes at most $\min(K-1,|V|)+1$, and A9 evaluates each $\theta_1$ at most once. The default variant thus uses $O(|V_1|\min(K,|V|)\log(|V|+1))$ maximum-flow computations, and the one with linear crossings $O(|V_1|\,|V|)$.

\section{Proof of Proposition~\ref{prop:comb} (minima on the total)}\label{app:comb}
\paragraph{(a)} Supplies, capacities and minima depend only on $w=\sum_kx^k$. Let $A(v)=\{(i,j):\tau_{ij}\le v\}$. For link sets $A_1\subseteq A_2$, let $W(A_1,A_2)$ be the largest $w(A_1)$ over the integral $w\ge0$ supported on $A_2$ with $w\le u$, row sums at most $a$, column sums at least $b$ and total $\sum_kF_k$, and $-\infty$ if there is none. For $K=2$ and, the waves being interchangeable, $\theta_1\le\theta_2$, we have $\FEAS(\theta)$ if and only if $W(A(\theta_1),A(\theta_2))\ge F_1$: a plan has $w(A(\theta_1))\ge F_1$, and conversely wave~1 can take any $F_1$ units of $w$ on $A(\theta_1)$ and wave~2 the rest. By Lemma~\ref{lem:F0}, whose proof does not use the demand constraints, at most $(mn+1)^2$ values $W$ suffice, and $K=1$ is the case $F_2=0$. Now let there be at most two finite times, $t_1\le t_2$, and put $W=W(A(t_1),A(t_2))$. If $W=-\infty$, there is no plan. Otherwise the waves of time at most $t_1$ have total volume at most $W$, and conversely any waves of total volume at most $W$ can take their units on $A(t_1)$ from a $w$ with $w(A(t_1))=W$, and the other waves take the rest. So $\OPT=rt_1+(\Kp-r)t_2$, where $r$ is the largest number of non-empty waves, smallest volumes first, of total volume at most $W$. (If there is no finite time, only the empty plan is possible.)

It remains to compute $W(A_1,A_2)$. If $\sum_jb_j>\sum_kF_k$, it is $-\infty$. Otherwise it is $\sum_kF_k$ minus the least cost of an integral flow of value $\sum_kF_k$ ($-\infty$ if there is none) in the network with arcs, bounds in brackets, $s\to o_i$ $[0,a_i]$, $o_i\to d_j$ $[0,u_{ij}]$ for $(i,j)\in A_2$, and $d_j\to t$ $[b_j,\sum_kF_k]$, where the arcs $o_i\to d_j$ with $(i,j)\notin A_1$ cost $1$ and all others $0$. After the standard transformation of the lower bounds, this asks for a flow of least cost that saturates all arcs out of its source. Keep integral node potentials $\phi$, initially $0$, such that every residual arc $xy$ has reduced cost $c(xy)+\phi(x)-\phi(y)\ge0$, and repeat: augment along residual source--sink paths of reduced cost $0$ until none remains; if the value is then still too small, raise $\phi$ by one at every node that is not reachable from the source along residual arcs of reduced cost $0$. A raise lowers reduced costs only on residual arcs that leave the reachable set, where they are at least $1$. Each raise increases the potential of the sink by one, and this potential is at most the cost of every simple residual source--sink path (the source keeps the potential $0$), which is less than the number of nodes. Hence, after at most as many raises as there are nodes, either the value is reached, at least cost because no residual arc has a negative reduced cost, or no residual path is left and the value is unattainable. Each round is one maximum flow and one search, and all numbers have polynomial length.

\paragraph{(b), (c)} Let $G$ be a bipartite graph with parts $X$ and $Y$ of $p\ge1$ nodes each and an edge set $E$, parallel edges allowed; some edges have one of the colours $1,\dots,h$. Let all supplies, capacities and minima be $1$. The origins are the nodes of $X$ and a node $o_e$ for each edge $e$, the destinations the nodes of $Y$ and a node $d_e$ for each $e$. For each edge $e=xy$ there are links $xd_e$, $o_ed_e$, $o_ey$, of times $t$, $h+1$, $2h+2-t$ if $e$ has colour $t$, and all of time $h+1$ if $e$ has no colour. In addition there are \emph{pads}, each a new origin and a new destination joined by one link: for each $t\le h$, equally many of the times $t$ and $2h+2-t$, and any number, possibly none, of time $h+1$. No other pairs are available. All volumes are $\nu$, and the number of origins is $K\nu$.

Total supply, minimum and volume are then $K\nu$, so every plan uses every origin and every destination exactly once: all pads and, for each edge $e=xy$, either $o_ed_e$ or both $xd_e$ and $o_ey$. The edges of the second kind form a perfect matching of $G$, and every perfect matching $Q$ of $G$ arises in this way. As $t$ and $2h+2-t$ add up to $2(h+1)$, the mean time of the $K\nu$ units is $h+1$, and $T_k$ is at least the mean time of the $\nu$ units of wave~$k$. So $\OPT\ge B:=(h+1)K$. Equality holds if and only if, for some $Q$, the units can be divided into waves each of whose units have the same time, that is, $\nu$ divides the number of units of every time. For $t\le h$ the units of time $t$, like those of time $2h+2-t$, are the pads of this time and one for each edge of colour $t$ in $Q$; if their number is divisible by $\nu$ for all $t\le h$, so is the number of units of time $h+1$.

(b) Let $h=1$, red being colour~$1$, let $0\le q\le p$ (otherwise the answer is no; graphs without nodes or with parts of different sizes are trivial), and let $\nu=p+|E|+1$. Take $\nu-q$ pads of each of the times $1$ and $3$, and $(K-3)\nu+2q+1$ of time $2$; the number of origins is $p+|E|+2(\nu-q)+(K-3)\nu+2q+1=K\nu$. A perfect matching with $q'$ red edges gives $\nu-q+q'$ units of time $1$, and $|q'-q|\le p<\nu$. So $\OPT\le B$ if and only if some perfect matching has exactly $q$ red edges.

(c) Membership in NP is as in Theorem~\ref{thm:DH}. Let $\mathcal T\subseteq\{1,\dots,p\}^3$; deciding whether some $p$ triples in $\mathcal T$ pairwise differ in every coordinate is NP-complete \citep[3-DIMENSIONAL MATCHING]{Karp1972}. Let $X=Y=\{1,\dots,p\}$, $h=p$ and $\nu=2$, let every $(x,y,t)\in\mathcal T$ be an edge $xy$ of colour $t$, and take one pad of every time in $\{1,\dots,2p+1\}\setminus\{p+1\}$ and, if $|\mathcal T|-p$ is odd, one of time $p+1$. The number of origins, $|\mathcal T|+3p$ or $|\mathcal T|+3p+1$, is even. So $\OPT\le B$ if and only if some perfect matching contains an odd number of edges of every colour, hence, as it has $p$ edges and there are $p$ colours, exactly one of every colour, that is, if and only if its edges are $p$ triples as required. All numbers are polynomially bounded.\qed

\paragraph{Loss of integrality} Already for $K=3$, the optimal value can become smaller if the shipments need not be integers. Let $m=n=4$ and $F=(1,2,2)$, let all supplies, capacities and minima be $1$ except $a_3=b_3=u_{33}=2$, and let the only links (writing $ij$ for $(i,j)$) be $11,22$ (time $1$), $21,32,43,14$ (time $2$) and $33,44$ (time $3$). Total volume, supply and minimum are all $5$, so all supplies and minima are met with equality, and an integral plan ships in total one unit on $33$ and one more on each link of $\{11,22,33,44\}$ or of $\{21,32,43,14\}$. In the first case three units have time $3$, so at least two waves have time $3$ and the value is at least $1+3+3$; in the second no unit has time $1$ and one has time $3$, so it is at least $2+2+3$; both are attained, so $\OPT=7$. But one unit on $33$ in wave~3, together with $\frac12$ on $11,22$ in wave~1, on $21,32,43,14$ in wave~2 and on $33,44$ in wave~3, is a plan with non-integral shipments and value $6$.

\end{document}


\maketitle
\noindent This supplement defines the benchmark instances and the experimental setup (Section~\ref{S:setup}) and gives additional computational results (Section~\ref{S:results}). Numbering without the prefix S refers to the paper.

\section{Benchmark instances and experimental setup}\label{S:setup}
\subsection{Instances}
An instance has $m$ origins, $n$ destinations, $K$ waves and a time range $T$. Each is produced by a pseudo-random generator from these parameters, the family, the replicate number and a fixed label, so that the generator returns the same instance whenever it is called with them. Unless Table~\ref{tab:S-families} states otherwise (the values of the parameters are in Table~\ref{tab:S-design}):
\begin{itemize}
\item every link is usable in every wave, with the same integer time $\tau_{ij}$, uniform on $\{1,\dots,T\}$;
\item capacities $u_{ij}$ are uniform on $\{5,\dots,30\}$ and supplies $a_i$ uniform on $\{20,\dots,60\}$;
\item wave-1 minima $b_j$ are uniform on $\{0,\dots,10\}$; if $\sum_jb_j>\sum_ia_i$, each is replaced by $\lfloor b_j\sum_ia_i/(2\sum_jb_j)\rfloor$;
\item $F_1=\sum_jb_j+\lfloor 0.3\,r\,(\sum_ia_i-\sum_jb_j)\rfloor$, with $r$ uniform on $[0,1)$;
\item the later waves together receive $\lfloor\rho(\sum_ia_i-F_1)\rfloor$ units, split among waves $2,\dots,K$ by a multinomial draw with equal probabilities, where $\rho=0.5$.
\end{itemize}

\begin{table}[h]\centering\small
\caption{Instance families: deviations from the common rules.}\label{tab:S-families}
\begin{tabular}{lp{12.2cm}}\toprule
Family & Definition \\\midrule
U & uniform: the common rules \\
SP & sparse: each link exists with probability $\min(1,10/n)$, and one uniformly random link of each origin exists in any case; $\rho=0.7$ \\
GEO & Euclidean: origins and destinations uniform in the unit square, $\tau_{ij}=\max(1,\lceil T\,d_{ij}/\sqrt2\rceil)$ with $d_{ij}$ the Euclidean distance; $\rho=0.8$ \\
HL & heavy load: $u_{ij}$ uniform on $\{1,\dots,5\}$, $a_i=\max(1,\lfloor0.6\sum_ju_{ij}\rfloor)$; $\rho=0.95$ \\
S1H & heavy first wave: $b_j=0$ except on $\max(1,\lfloor n/10\rfloor)$ random destinations, where $b_j$ is uniform on $\{10,\dots,40\}$; if $\sum_jb_j>\lfloor\sum_ia_i/2\rfloor$, each is replaced by $\lfloor b_j\lfloor\sum_ia_i/2\rfloor/\sum_jb_j\rfloor$; $F_1=\sum_jb_j+\lfloor0.5(\lfloor\sum_ia_i/2\rfloor-\sum_jb_j)\rfloor$ \\
T & tight: $u_{ij}$ uniform on $\{1,\dots,5\}$; $\rho=0.9$ \\
D & degenerate: times uniform on $\{1,2,3\}$; each link has capacity $0$ with probability $0.2$, each $b_j$ is set to $0$ with probability $0.5$, and each later-wave volume is set to $0$ with probability $0.2$ \\
S1R & first-wave-specific routes: as U, but each link is unavailable in wave~1 with probability $0.3$ (all links remain usable in the later waves) \\
INF & infeasible by construction: $\rho=1.2$; on odd replicates also $F_1=\sum_jb_j-1$ (if $\sum_jb_j=0$: $b_1=1$ and $F_1=0$) \\
distinct & all times distinct: the times are a random permutation of $1,\dots,mn$ \\
equal vol. & equal volumes: each later wave receives $\lfloor\lfloor0.5(\sum_ia_i-F_1)\rfloor/(K-1)\rfloor$ units \\
XL & the five published instances of \citet{XieLi2022}, embedded as in Definition~2 of the paper \\
$G(K,L)$ & the instance in the proof of Theorem~4 of the paper \\\bottomrule
\end{tabular}
\end{table}

\begin{table}[h]\centering\scriptsize\setlength{\tabcolsep}{2pt}
\caption{The 2{,}859 runs. Replicates per cell in parentheses; CPLEX with one thread unless stated; lin: TF-fast/lin, the linear-crossing variant of Section~4.1; the other variants are those of Table~\ref{tab:S-ablratio}; SEQ: both rules. The TE instances with $T=100$ are the first two replicates of the sequential-planning instances; after such repetitions 882 distinct instances remain.}\label{tab:S-design}
\begin{tabular}{@{}l>{\raggedright\arraybackslash}p{2.45cm}>{\raggedright\arraybackslash}p{2.2cm}>{\raggedright\arraybackslash}p{1.5cm}>{\raggedright\arraybackslash}p{1.75cm}>{\raggedright\arraybackslash}p{4.35cm}r@{}}\toprule
Experiment & Families & Sizes & $K$ & $T$ & Methods & runs \\\midrule
published & XL & five instances & 2 & & TF-fast, lin, ascending, CPLEX, Python reference, CJ2, Alg.-C & 35 \\
scaling & U, SP, GEO, HL, S1H, T, D & $50^2$--$1000^2$ & 5 & 1000 (3) & TF-fast, lin; CPLEX to $200^2$ (there 1) & 259 \\
one hour & U, HL & $100^2$ & 5 & 1000 (1) & CPLEX with 1 and 10 threads & 4 \\
waves & HL, SP & $200^2$ & 2--1000 & 1000 (3) & TF-fast, lin; CPLEX for $K=2,5,10,20$ (1) & 128 \\
distinct times & HL & $200^2$ & 5 & 2--$10^4$ (3) & TF-fast, lin; CPLEX for $T=2,10,100$ (1) & 51 \\
two waves & U, SP, GEO, HL & $50^2$--$1000^2$ & 2 & 1000 (3) & TF-fast, CJ2; CPLEX at $50^2$, $100^2$ & 144 \\
 & U & $10^2$, $20^2$ & 2 & 100 (3) & TF-fast, CPLEX, Alg.-C & 18 \\
ablation & GEO, HL, S1H & $200^2$, $500^2$ & 5, 10 & 1000 (3) & TF-fast and the four variants & 180 \\
infeasible & INF, D & $200^2$, $1000^2$ & 5 & 1000 (3) & TF-fast; CPLEX at $200^2$ & 18 \\
reference & U, HL & $10^2$, $20^2$, $30^2$ & 3 & 100 (3) & TF-fast, Python reference & 36 \\\midrule
sequential & nine (Table~\ref{tab:S-seq}) & $20^2$, $50^2$, $100^2$ & 2, 3, 5, 10 & 100 (5) & TF-fast, SEQ & 1{,}620 \\
TE & U, HL, GEO, SP & $20^2$, $50^2$, $100^2$ & 2, 3, 5 & 100 (2) & TF-fast, TE, TE$_{\mathrm{sym}}$ & 216 \\
 & HL & $50^2$ & 3, 5 & 5, 20, 1000 (2) & TF-fast, TE, TE$_{\mathrm{sym}}$ & 36 \\
adversarial & distinct & $50^2$--$300^2$ & 5, 50 & (2) & TF-fast, lin; CPLEX, TE$_{\mathrm{sym}}$ at $50^2$, $K=5$ & 36 \\
 & equal vol. & $200^2$ & 10, $10^2$, $10^3$ & 100 (2) & TF-fast & 6 \\
 & HL, SP & $200^2$ & $10^2$, $10^3$, $10^4$ & 5 (2) & TF-fast & 12 \\
 & $G(K,L)$ & $3\times2$ (twelve) & 2--1000 & & TF-fast, CPLEX, TE$_{\mathrm{sym}}$, SEQ & 60 \\\bottomrule
\end{tabular}
\end{table}

\subsection{The instance with real geography (Section~7.5)}\label{S:case}
The origins are the hubs of the United Nations Humanitarian Response Depot network at Brindisi, Accra, Kuala Lumpur, Panama City and Dubai \citep{WFPUNHRD}, and the destinations the capitals of the 48 economies of the World Bank region ``Sub-Saharan Africa'' \citep{WorldBankWDI}; every logistic parameter is synthetic. Link times are $\tau_{ij}=\lceil d_{ij}/800+3\rceil$ hours, where $d_{ij}$ is the great-circle distance in kilometres on a sphere of radius 6371\,km between the GeoNames coordinates of the capital (Equatorial Guinea: Malabo, its capital in 2022) \citep[CC BY 4.0]{GeoNames} and the Wikipedia coordinates of the hub \citep{WikipediaAPI}; the minima are $b_j=\lceil P_j/(2\times10^6)\rceil$, where $P_j$ is the 2022 population of the economy. Every hub holds 250 units and every lane has capacity 30; $F_1=\sum_jb_j+20=662$, and the later waves share 180 units equally. With ``readiness'', the links from Kuala Lumpur and Panama City take 24 extra hours in wave~1. Table~\ref{tab:S-casedata} gives $b_j$ and $\tau_{ij}$. The coordinate source matters for few links. With the World Bank's coordinates of the capitals four baseline links change, but no optimum of the 62 runs below. With Wikipedia's, only one baseline link changes, that from the Accra hub to the Accra destination: the two lie 0.75\,km apart, so that the link takes 4 hours, but at coinciding points it takes 3 hours, and the optimum is 1 or 3 hours lower in 28 of the 62 runs. The runs with another speed, or with $10^6$ persons per unit, need the coordinates and populations of the sources; the other 50 follow from Table~\ref{tab:S-casedata}.

The values for $K=2,3,4,6,10$ are in Section~7.5 of the paper. In the sensitivity analysis one parameter at a time takes another value (600 or 900\,km/h; 1 or 6 hours of handling; $10^6$ or $4\times10^6$ persons per unit; stock 200 or 400; lane capacity 20 or 60; later volume 90 or 270), for $K\in\{4,10\}$ and both scenarios: 52 runs with the baseline. Eight are infeasible, as CPLEX proves: with $10^6$ persons per unit the minima total 1{,}257 units, more than the stock, and with lane capacity 20 Abuja's minimum of 112 units exceeds the 100 of its five lanes. In the other 44, SEQ$_{\min}$ is 9--127\% above the optimum; SEQ$_{\max}$ attains it, except 24 for 23 ($K=4$) and 49 for 48 ($K=10$) with $4\times10^6$ persons per unit in both scenarios, and, with lane capacity 60, 34 for 24 and 78 for 48 with common times and 36 for 34 and 80 for 72 with readiness. TF-fast, TE$_{\mathrm{sym}}$ and CPLEX agree on all 54 optima. The values of the two rules are those of the wave-1 plans that our solver returned; other plans with the same ton-hours give other values in several of these runs.

\begin{table}[h]\centering\scriptsize\setlength{\tabcolsep}{2.6pt}
\caption{The instance with real geography: minima $b_j$ and link times $\tau_{ij}$ in hours from Brindisi (B), Accra (A), Kuala Lumpur (KL), Panama City (PC) and Dubai (D); destinations in alphabetical order of their capitals.}\label{tab:S-casedata}
\begin{tabular}{@{}lrrrrrr@{\hspace{8pt}}lrrrrrr@{\hspace{8pt}}lrrrrrr@{}}\toprule
Capital & $b_j$ & B & A & KL & PC & D & Capital & $b_j$ & B & A & KL & PC & D & Capital & $b_j$ & B & A & KL & PC & D \\\midrule
Abuja & 112 & 8 & 5 & 17 & 15 & 10 & Harare & 9 & 12 & 9 & 14 & 19 & 10 & Monrovia & 3 & 9 & 5 & 19 & 13 & 13 \\
Accra & 17 & 9 & 4 & 18 & 14 & 11 & Juba & 6 & 9 & 8 & 13 & 19 & 8 & Moroni & 1 & 11 & 10 & 12 & 21 & 9 \\
Addis Ababa & 63 & 9 & 9 & 12 & 20 & 7 & Kampala & 24 & 9 & 8 & 13 & 19 & 8 & N'Djamena & 10 & 7 & 6 & 15 & 16 & 9 \\
Antananarivo & 16 & 13 & 11 & 12 & 21 & 10 & Khartoum & 25 & 7 & 8 & 13 & 19 & 7 & Nairobi & 28 & 10 & 9 & 13 & 20 & 8 \\
Asmara & 2 & 8 & 9 & 12 & 19 & 6 & Kigali & 7 & 10 & 8 & 13 & 19 & 9 & Niamey & 13 & 8 & 5 & 17 & 15 & 11 \\
Bamako & 12 & 9 & 5 & 19 & 13 & 12 & Kinshasa & 52 & 10 & 6 & 16 & 17 & 10 & Nouakchott & 3 & 9 & 6 & 19 & 12 & 13 \\
Bangui & 3 & 9 & 6 & 15 & 17 & 9 & Libreville & 2 & 9 & 5 & 16 & 16 & 11 & Ouagadougou & 12 & 8 & 4 & 18 & 14 & 11 \\
Banjul & 2 & 9 & 6 & 20 & 12 & 13 & Lilongwe & 11 & 11 & 9 & 13 & 19 & 10 & Port Louis & 1 & 13 & 12 & 10 & 23 & 10 \\
Bissau & 2 & 9 & 6 & 20 & 12 & 13 & Lomé & 5 & 9 & 4 & 17 & 15 & 11 & Porto-Novo & 7 & 9 & 4 & 17 & 15 & 11 \\
Brazzaville & 4 & 10 & 6 & 16 & 17 & 10 & Luanda & 18 & 10 & 6 & 16 & 17 & 11 & Praia & 1 & 10 & 7 & 21 & 11 & 14 \\
Conakry & 8 & 9 & 5 & 19 & 13 & 13 & Lusaka & 11 & 11 & 8 & 14 & 19 & 10 & Pretoria & 32 & 13 & 9 & 14 & 19 & 11 \\
Dakar & 9 & 9 & 6 & 20 & 12 & 13 & Malabo & 1 & 9 & 5 & 16 & 16 & 10 & São Tomé & 1 & 9 & 5 & 17 & 15 & 11 \\
Dodoma & 33 & 10 & 9 & 13 & 20 & 9 & Maputo & 17 & 13 & 10 & 14 & 19 & 11 & Victoria & 1 & 11 & 11 & 10 & 22 & 8 \\
Freetown & 5 & 9 & 5 & 19 & 13 & 13 & Maseru & 2 & 13 & 10 & 14 & 19 & 12 & Windhoek & 2 & 12 & 8 & 15 & 17 & 12 \\
Gaborone & 2 & 13 & 9 & 14 & 18 & 11 & Mbabane & 1 & 13 & 10 & 14 & 19 & 11 & Yamoussoukro & 16 & 9 & 4 & 18 & 14 & 12 \\
Gitega & 7 & 10 & 8 & 14 & 19 & 9 & Mogadishu & 9 & 10 & 10 & 11 & 21 & 7 & Yaoundé & 14 & 9 & 5 & 16 & 16 & 10 \\
\bottomrule
\end{tabular}
\end{table}

\subsection{Software, timing and solver settings}\label{S:soft}
TF-fast and TE (with TE$_{\mathrm{sym}}$ as an option) are separate C++17 codes (Apple clang~21.0.0, \texttt{-O3}, one thread). The Python reference, CJ2, Alg.-C and the sequential planners are written in Python~3.13.5 with NumPy~2.5.4, SciPy~1.18.1 and NetworkX~3.7; the reference uses the maximum-flow routine of NetworkX, and Alg.-C (as specified by \citet{KaurJainSharmaDahiya2024}, run on the five published instances and on U at $10\times10$ and $20\times20$, three replicates each, with $T=100$; all its instances satisfy $\sum_ju_{ij}\ge a_i$ for every $i$) and the planners solve their integer and linear programmes (the latter by the dual simplex method) with HiGHS through SciPy. The computer has 4 performance and 6 efficiency cores and runs macOS~26.6. Each TF-fast, TE and CPLEX process first performs one untimed solve of a trivial instance; a run is timed five times if its first solve takes less than 1\,s, three times if it takes less than 60\,s, and once otherwise, and the median is reported. Fifteen CJ2 runs on SP instances were repeated after an error in our conversion of missing links had been corrected; all tables use the repeated runs. After pilot runs, in which U proved easy, the ascending scan slow on HL, and CPLEX unable to solve an HL instance in 900\,s, but before all runs reported here, the families SP, GEO, HL and S1H and the interval search A9 were added and CPLEX's planned limit of one hour was reduced to 300\,s (one hour in the long runs). The build of TF-fast used in the 2{,}859 runs was also checked on two further sets of random instances: 1{,}200 with two or three origins and destinations and $K\le4$ (947 feasible; on 150 of the 1{,}200 the times of wave~1 are drawn independently of $\tau$), against exhaustive enumeration, the Python reference and CPLEX on another mixed-integer formulation; and 700 of U, T, D, S1R, INF and the two adversarial families with 3 to 15 origins and destinations and $K\le8$ (501 feasible), against CPLEX on that formulation. CPLEX solved all of them before these runs within 120\,s each, except one of the 700, solved later in 132\,s; no value differed.

The timed call excludes the conversion of the input data and the ranking of the times for TF-fast and TE, TF-fast's split of $w$ into waves, and the construction of the model for CPLEX; for the other methods it covers the whole call, set-up included. The set-up, without the split of $w$, was recorded for TF-fast (at most 0.07\,s) and CPLEX (at most 3.11\,s). With it added on both sides, the 67 solved CPLEX runs of Section~7.2, the three infeasible ones included, are 27 to $2.0\times10^4$ times slower than TF-fast (geometric mean 526, median 409) instead of 35 to $1.4\times10^5$ (579, 411), and, without the three infeasible ones, the geometric mean is 529 instead of 549; the largest ratio is on an infeasible instance that TF-fast rejects by a pre-check. With the set-up added for TF-fast only, the geometric-mean ratio of CJ2 is 28 instead of 35 on SP, 2.3 instead of 2.4 on HL, 0.57 instead of 0.58 on U and 0.87 instead of 0.89 on GEO. The clock stops while the computer sleeps: during the one-thread one-hour CPLEX run on U the computer was asleep for about 20 minutes; the time given in the paper, 1{,}824\,s, excludes this interval (the wall-clock time was 3{,}017\,s), and the solver status is unaffected. In these one-hour runs TF-fast took 0.22\,s on HL and 0.09\,s on U.

CPLEX~22.2.0.0 was called through its Python interface on the compact MILP of Section~7.1, with the settings given there. Its time limit was 300\,s, except 600\,s on the published instances
and in the sensitivity analysis of Section~\ref{S:case}, one hour in the long runs of Section~7.2 and 120\,s on the adversarial instances; the limit of the threshold-enumeration methods was 100\,s (120\,s on the instance with real geography, not reached), and no other method reached a time limit. The model is not strengthened: declaring the flows continuous, ordering the later-wave thresholds like the volumes, as in TE$_{\mathrm{sym}}$, and aggregating the later waves by Lemma~3 of the paper would be natural strengthenings; we did not test them, and they might help CPLEX.

\subsection{The sequential planners}\label{S:seq}
For wave~1, SEQ$_{\min}$ and SEQ$_{\max}$ find the minimum time by binary search over $V_1$ with the oracle of Lemma~2 of the paper and then a plan of minimum (maximum) ton-hours at that time by linear programming on the network of that lemma. For a later wave with volume $F_k>0$, the minimum time $\theta^*$ is the least $\theta\in V$ with $\sum_i\min\bigl(a_i^{\mathrm{res}},\sum_{j:\tau_{ij}\le\theta}u_{ij}^{\mathrm{res}}\bigr)\ge F_k$ (as in the proof of Theorem~3 of the paper, applied to the residual data); the wave then fills the links of time at most $\theta^*$ one after the other in non-decreasing (SEQ$_{\min}$) or non-increasing (SEQ$_{\max}$) order of time, each with as much as its residual capacity, the remaining supply of its origin and the remaining volume allow. Links of equal time are taken in lexicographic order of $(i,j)$ (SEQ$_{\min}$) or in the reverse order (SEQ$_{\max}$). For SEQ$_{\max}$ this order is part of the rule (example in Section~7.5 of the paper).

\subsection{Optimality certificates}\label{S:cert}
After the experiments, a certificate was generated for each of the 882 instances with the network code of a later version of TF-fast and stored. For a feasible instance, it consists of a plan and of cuts in the networks $N_r$ of the proof of Lemma~4 of the paper, for ranges of wave-1 thresholds that together cover every $\theta_1\in V_1$ below the plan's value $U$. A cut $S$ with wave~1 on the links of time at most $\theta_1$ and the levels below $v$ open bounds, by conservation of flow across $S$, the volume that the later waves of time less than $v$ can ship beside any wave~1 of time at most $\theta_1$ (a negative bound excludes every such wave~1). If this bound is less than the sum $C_r$ of the $r$ smallest later volumes, the $r$-th smallest later-wave time is at least $v$, because the $r$ later waves of least time ship at least $C_r$ units. Adding these bounds over all positions gives a lower bound on the objective for every $\theta_1$ of the range, and the certificate is accepted only if this bound is at least $U$ throughout; for an infeasible instance, the cuts must exclude every plan, unless $F_1<\sum_jb_j$. This is the optimality part of the proof of Theorem~1 of the paper, with cut capacities in place of $\Phi_{\theta_1}$; all certificates rest on it. The checker (Python, exact integers) rebuilds each instance from its specification (NumPy~2.5.4), compares its SHA-256 hash with an inventory of the 882 instances and their reported values, checks the plan against Definition~1 of the paper and recomputes every cut capacity from the arcs. It shares no code with the solvers and uses neither Theorem~1, Lemma~3(b) nor Lemma~4 of the paper, nor any maximum-flow computation. All 882 certificates were accepted, each with the reported outcome: 26\,MB in all, at most 2.3\,MB each, generated in 46\,min of processor time and checked in 15\,s on the computer of Section~\ref{S:soft}, by then updated to macOS~27.2. An earlier, independently written checker for a previous version of the format accepted all 882 after conversion to that version, and one that uses no network accepted all 882. The runs on the instance with real geography (Section~\ref{S:case}) were not certified.

\section{Additional computational results}\label{S:results}
TF-fast/lin is the linear-crossing variant of Section~4.1; TL: time limit reached.

\subsection{Scaling and comparison with CPLEX (Section~7.2)}
Tables~\ref{tab:size}--\ref{tab:cplexgap} give the run times, the speed-ups of TF-fast over CPLEX and CJ2, and the CPLEX runs stopped by the time limit.

\begin{table}[htbp]\centering\scriptsize\setlength{\tabcolsep}{2.6pt}
\caption{Run times in seconds ($K=5$, times in $[1,1000]$; medians over the replicates). TL: 300\,s limit on every replicate; ($k$/3): only $k$ replicates solved, whose median is given. CPLEX was run on one replicate at $200\times200$ and on none above.}\label{tab:size}
\begin{tabular}{@{}lrrrrr@{\hspace{8pt}}rrrrr@{\hspace{8pt}}rrr@{}}\toprule
 & \multicolumn{5}{c}{TF-fast} & \multicolumn{5}{c}{TF-fast/lin} & \multicolumn{3}{c}{CPLEX} \\\cmidrule(r){2-6}\cmidrule(r){7-11}\cmidrule{12-14}
Family & $50^2$ & $100^2$ & $200^2$ & $500^2$ & $1000^2$ & $50^2$ & $100^2$ & $200^2$ & $500^2$ & $1000^2$ & $50^2$ & $100^2$ & $200^2$ \\\midrule
D & 0.001 & 0.002 & 0.009 & 0.064 & 0.252 & 0.001 & 0.002 & 0.007 & 0.052 & 0.206 & 0.092 & 0.628 & 3.796 \\
GEO & 0.051 & 0.111 & 0.453 & 2.609 & 9.138 & 0.023 & 0.065 & 0.227 & 1.297 & 5.189 & 263.6 (1/3) & TL & TL \\
HL & 0.065 & 0.225 & 0.720 & 3.607 & 21.2 & 0.113 & 0.493 & 2.166 & 12.8 & 58.3 & TL & TL & TL \\
S1H & 0.041 & 0.103 & 0.273 & 1.100 & 2.852 & 0.020 & 0.055 & 0.131 & 0.451 & 1.127 & 192.6 & 202.8 (2/3) & TL \\
SP & 0.009 & 0.027 & 0.061 & 0.147 & 0.246 & 0.005 & 0.014 & 0.036 & 0.102 & 0.224 & 32.6 & 84.7 & 284.8 \\
T & 0.068 & 0.209 & 0.736 & 4.360 & 14.5 & 0.065 & 0.203 & 0.496 & 2.302 & 8.789 & TL & TL & TL \\
U & 0.030 & 0.092 & 0.288 & 1.046 & 3.010 & 0.017 & 0.055 & 0.154 & 0.444 & 1.142 & 27.0 (2/3) & 139.1 (1/3) & TL \\
\bottomrule\end{tabular}\end{table}

\begin{table}[htbp]\centering\scriptsize\setlength{\tabcolsep}{3pt}
\caption{Speed-up of TF-fast over CPLEX and CJ2 on identical instances, $t(\text{method})/t(\text{TF-fast})$, timed calls only (set-up: Section~\ref{S:soft}), single thread. Geo-mean, median and range use only instances the other method solved; for time-limited runs only the lower bound limit$/t$(TF-fast) is known (last column: smallest such bound). XL: the five published instances of \protect\citet{XieLi2022}.}\label{tab:speedup}
\begin{tabular}{lllllllll}\toprule
Method & Family & runs & solved & geo-mean & median & range & TL & TL ratio \\ \midrule
CPLEX 1 thr & D & 10 & 10 & 269 & 272 & 126--433 & 0 & -- \\
CPLEX 1 thr & GEO & 13 & 7 & 1.41e3 & 2.79e3 & 280--5.70e3 & 6 & $\geq$662 \\
CPLEX 1 thr & HL & 21 & 6 & 1.05e3 & 1.14e3 & 489--2.31e3 & 15 & $\geq$74.6 \\
CPLEX 1 thr & INF & 3 & 3 & 1.78e3 & 308 & 135--1.36e5 & 0 & -- \\
CPLEX 1 thr & S1H & 7 & 5 & 3.21e3 & 2.91e3 & 1.47e3--7.08e3 & 2 & $\geq$1.07e3 \\
CPLEX 1 thr & SP & 17 & 15 & 911 & 1.49e3 & 90--7.58e3 & 2 & $\geq$1.84e3 \\
CPLEX 1 thr & T & 7 & 0 & -- & -- & -- & 7 & $\geq$470 \\
CPLEX 1 thr & U & 20 & 16 & 231 & 164 & 34.7--1.99e4 & 4 & $\geq$1.04e3 \\
CPLEX 1 thr & XL & 5 & 5 & 166 & 241 & 34.9--402 & 0 & -- \\
CPLEX 1 thr & ALL & 103 & 67 & 579 & 411 & 34.7--1.36e5 & 36 & $\geq$74.6 \\
CJ2 (K=2) & GEO & 15 & 15 & 0.888 & 0.732 & 0.436--2.51 & 0 & -- \\
CJ2 (K=2) & HL & 15 & 15 & 2.37 & 2.32 & 1.57--4.24 & 0 & -- \\
CJ2 (K=2) & SP & 15 & 15 & 34.8 & 28 & 13.3--149 & 0 & -- \\
CJ2 (K=2) & U & 15 & 15 & 0.585 & 0.538 & 0.25--1.5 & 0 & -- \\
CJ2 (K=2) & XL & 5 & 5 & 33.8 & 39.1 & 19.4--69.3 & 0 & -- \\
\bottomrule
\end{tabular}
\end{table}

\begin{table}[htbp]\centering\scriptsize\setlength{\tabcolsep}{3pt}
\caption{The 39 CPLEX runs stopped by the time limit, by group: number of runs, number with an incumbent, range of the lower bounds, range of the incumbents and range of the TF-fast optima. In every run the bound is at most the TF-fast optimum, which is at most the incumbent if there is one; of the 24 incumbents, four are optimal, nine are at most 3\% and eleven are 9--1192\% above the optimum.}\label{tab:cplexgap}
\begin{tabular}{@{}lllrrrlll@{}}\toprule
Experiment & Family & Size & $K$ & runs & with inc. & bounds & incumbents & optima \\\midrule
one hour & HL & $100\times 100$ & 5 & 2 & 2 & 1582.6--1583.2 & 1588--1589 & 1587 \\
$K$ & HL & $200\times 200$ & 10 & 1 & 1 & 588 & 10000 & 2819 \\
$K$ & HL & $200\times 200$ & 2 & 1 & 0 & 621.6 & -- & 626 \\
$K$ & HL & $200\times 200$ & 20 & 1 & 0 & 550 & -- & 5834 \\
$K$ & HL & $200\times 200$ & 5 & 1 & 1 & 0 & 5000 & 1709 \\
$K$ & SP & $200\times 200$ & 10 & 1 & 1 & 757.5 & 1201 & 1106 \\
$K$ & SP & $200\times 200$ & 20 & 1 & 1 & 678.4 & 20000 & 1548 \\
distinct times & HL & $200\times 200$ & 5 & 3 & 2 & 5.2--57.3 & 10--500 & 6--168 \\
scaling & GEO & $100\times 100$ & 5 & 3 & 0 & 14.2--15.6 & -- & 249--304 \\
scaling & GEO & $200\times 200$ & 5 & 1 & 0 & 0 & -- & 193 \\
scaling & GEO & $50\times 50$ & 5 & 2 & 2 & 259.2--322.1 & 360--398 & 355--394 \\
scaling & HL & $100\times 100$ & 5 & 3 & 3 & 1020--1043.8 & 5000 & 1587--1729 \\
scaling & HL & $200\times 200$ & 5 & 1 & 1 & 0 & 5000 & 1709 \\
scaling & HL & $50\times 50$ & 5 & 3 & 3 & 1332.2--1509.7 & 1565--1696 & 1564--1690 \\
scaling & S1H & $100\times 100$ & 5 & 1 & 1 & 40.6 & 54 & 49 \\
scaling & S1H & $200\times 200$ & 5 & 1 & 0 & 0 & -- & 38 \\
scaling & T & $100\times 100$ & 5 & 3 & 0 & 145.6--279.5 & -- & 423--446 \\
scaling & T & $200\times 200$ & 5 & 1 & 0 & 77 & -- & 217 \\
scaling & T & $50\times 50$ & 5 & 3 & 3 & 616.4--849.9 & 744--878 & 744--877 \\
scaling & U & $100\times 100$ & 5 & 2 & 0 & 15.7--45 & -- & 62--67 \\
scaling & U & $200\times 200$ & 5 & 1 & 0 & 24 & -- & 34 \\
scaling & U & $50\times 50$ & 5 & 1 & 1 & 132.9 & 161 & 161 \\
adversarial & distinct & $50\times 50$ & 5 & 2 & 2 & 303.9--367 & 354--382 & 351--382 \\
\bottomrule\end{tabular}\end{table}

\subsection{Threshold enumeration (Section~7.3)}
Table~\ref{tab:S-te} gives the cells to which Section~7.3 refers; the SP cells with $K=5$, where the ratio is about 900, $3\times10^3$ and $5\times10^3$ for TE and 200, 700 and 900 for TE$_{\mathrm{sym}}$ at $20^2$, $50^2$ and $100^2$, and the other cells enter Table~3 of the paper only.
Of the 22 threshold-enumeration runs stopped by the time limit (20 in this experiment and 2 on the adversarial instances), 10 returned an optimal incumbent without proving it.
\begin{table}[htbp]\centering\scriptsize\setlength{\tabcolsep}{2.5pt}
\caption{Threshold enumeration: the cells of U, GEO and HL with $K=5$, of U at $100^2$ with $K=2$ and $3$, and of HL with other time ranges (``times'': number of distinct positive times; two replicates each; ``time / ratio'' = median TE time and geometric mean of $t(\text{TE})/t(\text{TF-fast})$, to be read to about one significant figure (second series); TL = 100\,s limit on both replicates).}\label{tab:S-te}

\begin{tabular}{llrr r rrr rrr}\toprule
 & & & & TF-fast & \multicolumn{3}{c}{TE} & \multicolumn{3}{c}{TE$_{\mathrm{sym}}$} \\\cmidrule(lr){6-8}\cmidrule(lr){9-11}
Family & size & $K$ & times & time (s) & solved & time / ratio & calls & solved & time / ratio & calls \\\midrule
GEO & $20^2$ & 5 & 73 & 0.00211 & 2/2 & 1.79 / 798$\times$ & 22217 & 2/2 & 0.33 / 150$\times$ & 4480 \\
GEO & $50^2$ & 5 & 86 & 0.0149 & 2/2 & 14.50 / 768$\times$ & 27747 & 2/2 & 2.92 / 161$\times$ & 5571 \\
GEO & $100^2$ & 5 & 88 & 0.0471 & 2/2 & 9.69 / 188$\times$ & 5161 & 2/2 & 2.11 / 41.8$\times$ & 1156 \\
HL & $20^2$ & 5 & 100 & 0.0069 & 0/2 & TL / $\ge$1.27e+04$\times$ & 910791 & 0/2 & TL / $\ge$1.27e+04$\times$ & 1147725 \\
HL & $50^2$ & 5 & 100 & 0.0329 & 0/2 & TL / $\ge$2.93e+03$\times$ & 119200 & 0/2 & TL / $\ge$2.93e+03$\times$ & 136279 \\
HL & $100^2$ & 5 & 100 & 0.098 & 0/2 & TL / $\ge$774$\times$ & 24790 & 0/2 & TL / $\ge$774$\times$ & 28298 \\
U & $20^2$ & 5 & 98 & 0.00198 & 2/2 & 0.14 / 54.7$\times$ & 2141 & 2/2 & 0.04 / 20.5$\times$ & 650 \\
U & $50^2$ & 5 & 100 & 0.0097 & 2/2 & 0.45 / 47.1$\times$ & 959 & 2/2 & 0.16 / 16.4$\times$ & 354 \\
U & $100^2$ & 2 & 100 & 0.0159 & 2/2 & 0.10 / 6.14$\times$ & 115 & 2/2 & 0.10 / 6.13$\times$ & 115 \\
U & $100^2$ & 3 & 100 & 0.0193 & 2/2 & 0.12 / 6.33$\times$ & 124 & 2/2 & 0.12 / 6.34$\times$ & 124 \\
U & $100^2$ & 5 & 100 & 0.0261 & 2/2 & 0.24 / 9.27$\times$ & 140 & 2/2 & 0.36 / 13.2$\times$ & 140 \\
HL ($T$=5) & $50^2$ & 3 & 5 & 0.00252 & 2/2 & 0.01 / 3.65$\times$ & 19 & 2/2 & 0.01 / 3.63$\times$ & 19 \\
HL ($T$=20) & $50^2$ & 3 & 20 & 0.00759 & 2/2 & 0.13 / 18.2$\times$ & 248 & 2/2 & 0.12 / 17.1$\times$ & 230 \\
HL ($T$=1000) & $50^2$ & 3 & 918 & 0.0234 & 0/2 & TL / $\ge$4.08e+03$\times$ & 228922 & 0/2 & TL / $\ge$4.08e+03$\times$ & 235153 \\
HL ($T$=5) & $50^2$ & 5 & 5 & 0.00436 & 2/2 & 0.23 / 49.4$\times$ & 334 & 2/2 & 0.07 / 14.9$\times$ & 115 \\
HL ($T$=20) & $50^2$ & 5 & 20 & 0.0155 & 2/2 & 26.34 / 1.74e+03$\times$ & 32599 & 2/2 & 4.00 / 269$\times$ & 5673 \\
HL ($T$=1000) & $50^2$ & 5 & 911 & 0.0588 & 0/2 & TL / $\ge$1.51e+03$\times$ & 126243 & 0/2 & TL / $\ge$1.51e+03$\times$ & 124452 \\
\bottomrule\end{tabular}

\end{table}

\subsection{Number of waves, number of distinct times, and two waves (Section~7.4)}
Tables~\ref{tab:ksens}--\ref{tab:S-adv} give the run times behind Section~7.4. Against the default, TF-fast/lin is 1.2--18 times slower on HL for $K\le20$, but 1.2--1.3 times faster on HL for $K\ge50$ and 1.2--1.9 times faster on SP for $K\ge3$ (Table~\ref{tab:ksens}). On the instances of Table~\ref{tab:ksens}, CPLEX was run only for $K\in\{2,5,10,20\}$, on one replicate (300\,s), and solved SP with $K=2$ (3.9\,s) and $K=5$ (285\,s); on those of Table~\ref{tab:S-omega} it was run only for $T\in\{2,10,100\}$, on one replicate, and solved none. On those of Table~\ref{tab:k2} it was run at $50^2$ and $100^2$ and solved all 24 instances, with median times of 3.2 and 136\,s (GEO), 3.8 and 34\,s (HL), 0.17 and 1.2\,s (SP) and 1.2 and 7.5\,s (U). On the twelve instances $G(K,L)$, $K\in\{2,10,100,1000\}$, $L\in\{10,10^3,10^6\}$, TF-fast, CPLEX and TE$_{\mathrm{sym}}$ returned $L+K-1$ and both sequential rules $KL-1$, as the proof of Theorem~4 shows; the largest median times were 0.0001\,s (TF-fast), 0.013\,s (CPLEX) and 0.24\,s (TE$_{\mathrm{sym}}$).
\begin{table}[htbp]\centering\scriptsize\setlength{\tabcolsep}{3pt}
\caption{Median run time (s) against the number of waves $K$ ($200\times200$, times in $[1,1000]$).}\label{tab:ksens}
\begin{tabular}{llrrrrrrrrrr}\toprule
Family & $K$ & 2 & 3 & 5 & 10 & 20 & 50 & 100 & 200 & 500 & 1000 \\\midrule
HL & TF-fast & 0.076 & 0.258 & 0.719 & 1.917 & 3.203 & 11.4 & 11.7 & 21.2 & 24.8 & 26.0 \\
 & TF-fast/lin & 1.403 & 1.567 & 2.152 & 2.693 & 3.845 & 9.840 & 9.428 & 17.2 & 19.1 & 20.2 \\
SP & TF-fast & 0.010 & 0.031 & 0.061 & 0.065 & 0.163 & 0.276 & 0.264 & 0.514 & 0.459 & 0.403 \\
 & TF-fast/lin & 0.024 & 0.026 & 0.036 & 0.038 & 0.087 & 0.147 & 0.153 & 0.342 & 0.260 & 0.289 \\\bottomrule
\end{tabular}
\end{table}
\begin{table}[htbp]\centering\scriptsize\setlength{\tabcolsep}{3pt}
\caption{Median TF-fast time (s) on HL, $200\times200$, $K=5$, against the time range $T$ (the number of distinct times is close to $\min(T,mn)$).}\label{tab:S-omega}

\begin{tabular}{lrrrrrrrr}\toprule
time range $T$ & 2 & 5 & 10 & 30 & 100 & 300 & 1000 & $10^4$ \\\midrule
binary-search crossings (default) & 0.0216 & 0.0491 & 0.119 & 0.376 & 0.346 & 0.415 & 0.714 & 1.71 \\
linear crossings (TF-fast/lin) & 0.0162 & 0.0303 & 0.0827 & 0.294 & 0.302 & 0.627 & 2.16 & 18.8 \\
\bottomrule\end{tabular}

\end{table}

\begin{table}[htbp]\centering\scriptsize\setlength{\tabcolsep}{3pt}
\caption{Two waves ($K=2$, times in $[1,1000]$, three replicates): median run times (s) of TF-fast and CJ2. CJ2's times include its set-up, TF-fast's do not (Section~\ref{S:soft}).}\label{tab:k2}
\begin{tabular}{@{}lrrrrr@{\hspace{10pt}}rrrrr@{}}\toprule
 & \multicolumn{5}{c}{TF-fast} & \multicolumn{5}{c}{CJ2} \\\cmidrule(r){2-6}\cmidrule{7-11}
Family & $50^2$ & $100^2$ & $200^2$ & $500^2$ & $1000^2$ & $50^2$ & $100^2$ & $200^2$ & $500^2$ & $1000^2$ \\\midrule
GEO & 0.011 & 0.029 & 0.093 & 0.740 & 2.742 & 0.018 & 0.034 & 0.086 & 0.383 & 1.668 \\
HL & 0.007 & 0.019 & 0.076 & 0.683 & 2.783 & 0.025 & 0.058 & 0.175 & 1.193 & 5.167 \\
SP & 0.002 & 0.005 & 0.010 & 0.033 & 0.052 & 0.029 & 0.078 & 0.280 & 1.717 & 5.934 \\
U & 0.010 & 0.027 & 0.109 & 0.899 & 2.706 & 0.014 & 0.025 & 0.059 & 0.229 & 0.983 \\
\bottomrule\end{tabular}\end{table}

\begin{table}[htbp]\centering\scriptsize\setlength{\tabcolsep}{3pt}
\caption{Adversarial instances and $K\gg|V|$: optima of the two replicates (increasing) and median times; --: not run. ``distinct'': all times distinct (a permutation of $1,\dots,mn$, whatever $T$); ``equal vol.'': equal later-wave volumes; HL and SP: time range $T=5$, so $|V|=6$.}\label{tab:S-adv}

\begin{tabular}{llrrlrr}\toprule
Family & size & $K$ & $T$ & optimum & TF-fast (s) & TF-fast/lin (s) \\\midrule
distinct & $50^2$ & 5 & 100 & 351/382 & 0.040 & 0.018 \\
distinct & $50^2$ & 50 & 100 & 1111/1467 & 0.184 & 0.105 \\
distinct & $100^2$ & 5 & 100 & 773/884 & 0.213 & 0.096 \\
distinct & $100^2$ & 50 & 100 & 2545/2586 & 1.366 & 0.746 \\
distinct & $200^2$ & 5 & 100 & 1453/1543 & 1.264 & 0.680 \\
distinct & $200^2$ & 50 & 100 & 4683/5346 & 6.940 & 3.660 \\
distinct & $300^2$ & 5 & 100 & 2480/2781 & 3.681 & 1.920 \\
distinct & $300^2$ & 50 & 100 & 8291/10008 & 22.670 & 10.570 \\
equal vol. & $200^2$ & 1000 & 100 & 1002/1004 & 0.046 & -- \\
HL & $200^2$ & 10000 & 5 & 14663/16177 & 0.071 & -- \\
SP & $200^2$ & 10000 & 5 & 3570/3606 & 0.002 & -- \\
\bottomrule\end{tabular}

\end{table}

\subsection{Ablation (Section~7.4)}
Table~\ref{tab:S-ablratio} gives the ratios and the longest run times behind Section~7.4.
\begin{table}[htbp]\centering\small
\caption{Ablation: geometric mean of $t(\text{variant})/t(\text{default})$ over 12 instances per family ($200^2$ and $500^2$; $K\in\{5,10\}$; times in $[1,1000]$; above 1: the default is faster), and longest run time over the 36 instances.}\label{tab:S-ablratio}
\begin{tabular}{lrrrr}\toprule
Variant & GEO & HL & S1H & longest (s) \\\midrule
default & 1 & 1 & 1 & 19.9 \\
linear crossings (A4 off) & 0.51 & 2.06 & 0.46 & 26.4 \\
ascending scan (A9 off) & 0.44 & 12.0 & 0.35 & 165 \\
linear crossings and ascending scan (A4, A9 off) & 0.34 & 72.2 & 0.24 & 885 \\
ascending scan without bounds (A6, A9 off) & 53.7 & 65.1 & 65.3 & 795 \\\bottomrule
\end{tabular}
\end{table}

\subsection{Joint versus sequential planning (Section~7.5)}
Table~\ref{tab:S-seq} gives the results by family and by size. At $20^2$, $50^2$ and $100^2$ the means are 1.173, 1.205 and 1.216 (SEQ$_{\min}$) and 1.107, 1.133 and 1.118 (SEQ$_{\max}$) in family T, and 1.047, 1.048 and 1.060 for SEQ$_{\max}$ at $K=2$; in every other family but D, and for every other $K$ and rule, the mean at $100^2$ is below that at $20^2$.
\begin{table}[htbp]\centering\footnotesize\setlength{\tabcolsep}{3pt}
\caption{Sequential versus joint planning by family (60 instances each, $20^2$--$100^2$, $K\in\{2,3,5,10\}$, times in $[1,100]$; no sequential plan was infeasible) and, for the eight common-time families, by size. ``$>$OPT'': number of instances with $\SEQ>\OPT$; mean and max of $\SEQ/\OPT$.}\label{tab:S-seq}

\begin{tabular}{lr rrr rrr}\toprule
 & & \multicolumn{3}{c}{SEQ$_{\min}$ (fastest lanes first)} & \multicolumn{3}{c}{SEQ$_{\max}$ (keep fast lanes)} \\
\cmidrule(lr){3-5}\cmidrule(lr){6-8}
Family & inst. & $>$OPT & mean & max & $>$OPT & mean & max \\\midrule
Adversarial (equal volumes) & 60 & 57 & 1.307 & 2.267 & 45 & 1.087 & 1.375 \\
D & 60 & 0 & 1.000 & 1.000 & 0 & 1.000 & 1.000 \\
GEO & 60 & 60 & 1.220 & 1.765 & 57 & 1.101 & 1.341 \\
HL & 60 & 39 & 1.113 & 1.916 & 39 & 1.092 & 1.870 \\
S1H & 60 & 59 & 1.376 & 2.184 & 50 & 1.135 & 1.560 \\
SP & 60 & 59 & 1.377 & 2.141 & 59 & 1.135 & 1.451 \\
T & 60 & 47 & 1.198 & 1.862 & 44 & 1.119 & 1.585 \\
U & 60 & 56 & 1.326 & 2.674 & 42 & 1.094 & 1.349 \\
S1R$^\dagger$ & 60 & 57 & 1.254 & 1.765 & 46 & 1.076 & 1.314 \\
\midrule
size $20\times20$ & 160 & 129 & 1.280 & 2.674 & 120 & 1.117 & 1.870 \\
size $50\times50$ & 160 & 129 & 1.245 & 2.048 & 115 & 1.095 & 1.585 \\
size $100\times100$ & 160 & 119 & 1.193 & 2.027 & 101 & 1.073 & 1.544 \\
\midrule all common-time & 480 & 377 & 1.240 & 2.674 & 336 & 1.095 & 1.870 \\
\bottomrule\end{tabular}

\par\smallskip{\footnotesize $^\dagger$First-wave-specific routes with $\tau^1\ge\tau$, covered by Theorem~3 of the paper.}
\end{table}